\documentclass[hidelinks,onefignum,onetabnum]{siamart251216}
\usepackage{amsfonts,mathtools,bm}
\usepackage{booktabs,array}
\usepackage{graphicx}
\usepackage{enumitem}
\usepackage[numbers,square]{natbib}
\usepackage{xcolor}
\usepackage{microtype}
\setlist[itemize]{leftmargin=1.55em,itemsep=0.12em,topsep=0.18em}
\newsiamremark{remark}{Remark}
\newsiamremark{assumption}{Assumption}
\newsiamremark{example}{Example}
\renewcommand{\qed}{\unskip\nobreak\hfill\proofbox}
\newcommand{\R}{\mathbb{R}}

\newcommand{\dist}{\operatorname{dist}}
\newcommand{\kappasp}{\kappa_{\mathrm{sp}}}
\headers{Compatible Weight-Adjusted Mass Preconditioning}{J. Owezarek and W. Barham}
\title{Compatible Weight-Adjusted Mass Preconditioning\thanks{\textbf{Funding:} WB was supported by the Laboratory Directed Research and Development program of Los Alamos National Laboratory, under project number 20251151PRD1. Los Alamos National Laboratory report number LA-UR-26-30710.}}
\author{Julian Owezarek\thanks{Department of Mathematics, Technical University of Munich, Garching, Germany, and Numerical Methods in Plasma Physics, Max Planck Institute for Plasma Physics, Garching, Germany (\email{julian.owezarek@tum.de}; corresponding author).}
\and William Barham\thanks{Theoretical Division, Los Alamos National Laboratory, Los Alamos, NM, USA.}}
\begin{document}
\maketitle
\begin{abstract}
The weight-adjusted approximation of the inverse of a weighted mass matrix requires only two solves with the unweighted mass matrix and one product with the mass matrix of the reciprocal weight.
Instead of replacing the mass matrix, as in weight-adjusted discontinuous Galerkin methods, we analyze it as a preconditioner for arbitrary finite-dimensional subspaces of scalar- or vector-valued $L^2$ and uniformly positive definite scalar or matrix weights.
We prove sharp, mesh-independent bounds: all eigenvalues of the preconditioned mass matrix lie between one and the ratio of the arithmetic and harmonic means of the weight's extreme eigenvalues, and they cluster near one when the space nearly contains its image under multiplication by the weight.
For spline spaces with identical component spaces, the condition number converges to one at least quadratically in the mesh size for smooth weights; for mixed-component spaces, it need not.
We apply the preconditioner to mapped spline de Rham sequences. For each space, the complementary Piola transform with the inverse material tensor induces exactly the reciprocal weight.
In two- and three-dimensional experiments, it requires fewer conjugate gradient iterations than the Jacobi, Kronecker and Loli--Sangalli--Tani preconditioners. For the $H(\mathrm{curl})$ and $H(\mathrm{div})$ spaces, it reduces the condition number three- to sevenfold and the solve time two- to fivefold relative to the best alternative. Scalar-space solve times are comparable.
\end{abstract}

\section{Introduction}
\label{sec:introduction}

Repeated solves with high-order finite element mass matrices, for example in explicit time stepping and in $L^2$ projections, can be costly \cite{loli2022easy,chan2018multipatch}. For tensor-product splines, the unweighted mass matrix is built from Kronecker products of univariate mass matrices and can be inverted by one-dimensional banded solves. Curvilinear geometries and spatially varying materials introduce a weight that generally destroys this Kronecker structure, and direct factorizations of the weighted mass matrix become expensive, particularly in three dimensions. For maximum-regularity tensor-product spline spaces, the mass-matrix condition number grows exponentially with the degree in numerical experiments \cite[Tables~6--7]{gahalaut2014condition}, see also \cite{loli2022easy}, consistent with classical estimates for the B-spline basis \cite{deboor1972calculating,deboor1976splines,scherer1999new}. Effective preconditioning is therefore important for iterative solves.

The weight-adjusted mass approximation addresses the cost of these solves by replacing the inverse of a weighted mass matrix with a cheaper-to-apply approximation, thus defining a modified discretization. This approximation involves two solves with the unweighted mass matrix and one product with the mass matrix of the reciprocal weight. A quadrature-based equivalent of this approximation appears already in \cite{koutschan2012maxwell}. Chan, Hewett and Warburton analyzed the approximation for scalar weights in WADG methods \cite{chan2017heterogeneous,chan2017curvilinear}, and Chan extended it to matrix-valued weights \cite{chan2018matrixweights}. Chan and Evans then extended this construction to tensor-product splines, approximating the patch mass matrices of a multi-patch isogeometric DG method with the Jacobian determinant of the parametrization as scalar weight \cite{chan2018multipatch}. 

Alternatively, the weight-adjusted mass approximation can serve as a preconditioner for the original Galerkin mass matrix, leaving the discrete inner product unchanged, at the cost of an iterative PCG solve of the original system. Previous WADG analyses establish norm equivalence for scalar weights \cite[Lemma~4.3]{chan2017heterogeneous} and matrix-valued weights \cite[Lemma~4.4]{chan2018matrixweights}, including the geometric weight $w=J$ on curvilinear meshes \cite{chan2017curvilinear}. Our work strengthens these eigenvalue bounds for the preconditioned mass matrix. Beyond these bounds, the spectral behavior of weight-adjusted preconditioning on general finite-dimensional spaces, and its application to compatible finite element spaces, have, to our knowledge, not been analyzed.

Loli, Sangalli and Tani compared the weight-adjusted approximation of Chan and Evans as a preconditioner with their diagonally scaled Kronecker preconditioner for scalar isogeometric mass matrices \cite{loli2022easy}. We refer to their preconditioner as LST, from the authors' last names. In their experiments, they report lower condition numbers of the preconditioned mass matrix for the Chan--Evans preconditioner on domains with regular parametrizations, but higher ones on domains with singular parametrizations. Because each Chan--Evans PCG iteration costs about twice as much as an LST iteration, LST reduces the error faster at equal cost in all their tests. Thus, their scalar comparison shows that condition-number gains do not necessarily reduce solve time. Our experiments show a different balance for compatible vector spaces: the weight-adjusted preconditioner has its clearest solve-time advantage there, while scalar solve times are comparable to the best competitor.

In this paper, we analyze the weight-adjusted approximation as a WeigHt-Adjusted Mass (WHAM) preconditioner and make four contributions. First, for any finite-dimensional space and any bounded, uniformly positive definite scalar or matrix weight, we prove that all eigenvalues of the preconditioned mass matrix lie between one and the ratio of the arithmetic and harmonic means of the extreme eigenvalues of the weight, independently of the space and hence of the mesh, and both bounds are sharp. We prove that the eigenvalues converge to one if the space approximates its image under multiplication by the weight increasingly well, as measured by a multiplier defect. Section~\ref{sec:background} states these results informally (Theorem~\ref{thm:intro-main-result}), and Section~\ref{sec:general-wam} proves them. Second, in Section~\ref{sec:compatible-realization} we apply these bounds to mapped spline de Rham spaces: under fixed-degree quasi-uniform refinement and smooth logical weights, we prove that the eigenvalues converge to one at least quadratically in $h$ for identical component spaces or diagonal logical weights. Example~\ref{ex:mixed-component-defect} shows that full-spectrum convergence can fail for mixed-component spaces. Proposition~\ref{prop:regularity-rayleigh} gives convergence of regularity-restricted Rayleigh quotients under suitable assumptions. Consequently, for functions with a uniformly bounded relative $H^s$ norm, the share of the weighted $L^2$ norm in eigenspaces whose eigenvalues stay bounded away from one vanishes as $h\to0$ (Remark~\ref{rem:rough-eigenvectors}).

Third, each space of a mapped spline de Rham sequence on a single patch \cite{buffa2010isogeometric,buffa2011isogeometric,buffa2014isogeometric} induces a weight combining the geometry and the material tensor, and we show that the reciprocal weight arises as the natural weight of a complementary space whose pairing with the original space has the reference mass matrix as its matrix (Section~\ref{sec:complementary}). This construction grew out of a study of the discrete Hodge stars of Kapidani and V\'azquez \cite{kapidani2022high,kapidani2023high}. With the complementary pairing, the matrix of the composition of the two Hodge stars is the WHAM-preconditioned mass matrix (Appendix~\ref{app:hodge}). Finally, in Section~\ref{sec:implementation} we describe the preconditioner's tensor-product implementation, cost, and adaptation to homogeneous boundary conditions, and in Section~\ref{sec:numerics} we compare the WHAM preconditioner with standard alternatives in two and three dimensions, including a time-domain Maxwell problem. It always requires the fewest PCG iterations among those tested, with the clearest solve-time advantage for vector-valued spaces. Appendices~\ref{app:mappings} and~\ref{app:spline-multiplier} specify the spline spaces and Piola maps and prove a superapproximation estimate, respectively.

\section{Weight-adjusted mass approximation}
\label{sec:background}

\subsection{Weighted mass matrices and the weight-adjusted inverse}
\label{sec:intro_mass_inversion_wa}
On a bounded open $\widehat\Omega\subset\R^d$, write $(u,v):=\int_{\widehat\Omega}u\cdot v\,d\widehat x$ and $\|v\|:=(v,v)^{1/2}$ for the inner product and norm of $L^2(\widehat\Omega;\R^m)$. Let $\widehat V_h\subset L^2(\widehat\Omega;\R^m)$ be finite-dimensional with basis $\{\widehat\phi_i\}_{i=1}^N$, and let $G:\widehat\Omega\to\R^{m\times m}$ be a measurable, symmetric weight.

We assume uniform positive definiteness with constants $0<g_{\min}\le g_{\max}$,
\begin{equation}
\label{eq:G-ellipticity}
    g_{\min}I\preceq G(\widehat x)\preceq g_{\max}I
    \qquad\text{a.e. in }\widehat\Omega,
\end{equation}
where $X\preceq Y$ means that $Y-X$ is positive semidefinite. Then $G^{-1}$ satisfies \eqref{eq:G-ellipticity} with the bounds $g_{\max}^{-1}$ and $g_{\min}^{-1}$. We write $\|v\|_G^2:=(Gv,v)$ and denote by
\begin{equation}
\label{eq:intro-mass}
    \widehat M_{ij}=\int_{\widehat\Omega}\widehat\phi_j\cdot\widehat\phi_i\,d\widehat x,
    \qquad
    (M_G)_{ij}=\int_{\widehat\Omega}G\,\widehat\phi_j\cdot\widehat\phi_i\,d\widehat x
\end{equation}
the unweighted (reference) mass matrix and the $G$-weighted mass matrix. We define $M_{G^{-1}}$ analogously. In the applications considered here, $\widehat V_h$ is a tensor-product spline space and $G$ combines the geometry of a mapped domain with a physical material tensor.

The weight-adjusted inverse \cite{chan2017heterogeneous,chan2017curvilinear,chan2018matrixweights} is
\begin{equation}
\label{eq:intro-BG}
    B_G:=\widehat M^{-1}M_{G^{-1}}\widehat M^{-1}\approx M_G^{-1}.
\end{equation}
Applying $B_G$ requires two solves with $\widehat M$ and one product with $M_{G^{-1}}$. Chan, Hewett and Warburton proved norm equivalence of the scalar weight-adjusted and $L^2$ inner products \cite{chan2017heterogeneous}. A direct comparison of the weighted and weight-adjusted mass forms gives the eigenvalue bounds $g_{\min}/g_{\max}\le\lambda_i(B_GM_G)\le g_{\max}/g_{\min}$.

\subsection{Preconditioned conjugate gradients and main result}
\label{sec:pcg-main-result}
Both $B_G$ and $M_G$ are SPD. The PCG method with preconditioner $B_G$ is therefore equivalent to the conjugate gradient method applied to the SPD matrix $B_G^{1/2}M_GB_G^{1/2}$, which has the same eigenvalues as $B_GM_G$. Its convergence is governed by the condition number
\begin{equation}
\label{eq:intro-kappasp}
    \kappasp(B_GM_G):=
    \frac{\lambda_{\max}(B_GM_G)}{\lambda_{\min}(B_GM_G)}
    =\kappa_2\bigl(B_G^{1/2}M_GB_G^{1/2}\bigr)
\end{equation}
through the classical estimate \citep[Section~6.11.3, equation~(6.128), Section~9.2]{saad2003iterative}
\begin{equation}
\label{eq:intro-cg}
    \|\mathbf e_k\|_{M_G}
    \le 2\left(\frac{\sqrt{\kappasp(B_GM_G)}-1}{\sqrt{\kappasp(B_GM_G)}+1}\right)^{k}\|\mathbf e_0\|_{M_G},
\end{equation}
where $\mathbf e_k$ denotes the error after $k$ iterations and $\|\mathbf e\|_{M_G}^2=\mathbf e^TM_G\mathbf e$. A good preconditioner therefore yields a condition number that is bounded independently of the mesh and close to one. For $\kappasp(B_GM_G)=1+\varepsilon$ with $\varepsilon$ small, the per-iteration factor in \eqref{eq:intro-cg} is approximately $\varepsilon/4$. The estimate uses only the extreme eigenvalues. A favorable distribution of the remaining eigenvalues can lead to faster convergence. Our main result, proved in Section~\ref{sec:general-wam}, sharpens the eigenvalue bounds of Section~\ref{sec:intro_mass_inversion_wa}.

\begin{theorem}[Main result, informal]
\label{thm:intro-main-result}
Let $G$ be as above, with bounds $g_{\min}$ and $g_{\max}$ independent of $h$, and let $B_G$ be defined by \eqref{eq:intro-BG}. Then, independently of the mesh,
\begin{equation}
\label{eq:intro-main-bounds}
    1\le \lambda_i(B_GM_G)\le \frac{(g_{\min}+g_{\max})^2}{4g_{\min}g_{\max}}.
\end{equation}
The same upper bound holds for $\kappasp(B_GM_G)$. Moreover, let
$\dist_{L^2}(f,\widehat V_h):=\inf_{\widehat z_h\in\widehat V_h}\|f-\widehat z_h\|$, and
\begin{equation}
\label{eq:delta}
    \delta_h(G):=\sup_{0\ne\widehat v_h\in\widehat V_h}
    \frac{\dist_{L^2}(G\widehat v_h,\widehat V_h)}{\|\widehat v_h\|}.
\end{equation}
Then
\begin{equation}
\label{eq:intro-main-delta}
    1\le \lambda_i(B_GM_G)
    \le 1+\frac{\delta_h(G)^2}{g_{\min}^2}.
\end{equation}
In particular, if $\delta_h(G)\to0$ as $h\to0$, all eigenvalues of $B_GM_G$ converge to one.
\end{theorem}

\section{Spectral analysis of weight-adjusted mass preconditioning}
\label{sec:general-wam}

\subsection{Projected multiplication}
We use the setting of Section~\ref{sec:intro_mass_inversion_wa}. Throughout this section all functions are defined on $\widehat\Omega$, and to lighten the notation we write $v_h$ instead of $\widehat v_h$.

For a linear operator $T:\widehat V_h\to\widehat V_h$, we denote by $[T]\in\R^{N\times N}$ its matrix in the basis $\{\widehat\phi_i\}$: if $v_h=\sum_j\mathbf v_j\widehat\phi_j$, then $Tv_h=\sum_i([T]\mathbf v)_i\widehat\phi_i$. In particular, $[ST]=[S][T]$. Let $\widehat\Pi_h$ be the $L^2$-orthogonal projection onto $\widehat V_h$, and define projected multiplication by $G$,
\begin{equation}
\label{eq:TG-def}
    T_G:\widehat V_h\to\widehat V_h,
    \qquad
    T_Gv_h:=\widehat\Pi_h(Gv_h).
\end{equation}
Then $[T_G] = \widehat M^{-1}M_G$, and for $B_G=\widehat M^{-1}M_{G^{-1}}\widehat M^{-1}$,
\begin{equation}
\label{eq:BG-composition}
    B_GM_G=[T_{G^{-1}}]\,[T_G]=[T_{G^{-1}}T_G],
    \qquad
    T_{G^{-1}}T_G=\widehat\Pi_hG^{-1}\widehat\Pi_hG.
\end{equation}
Weight adjustment thus replaces the identity $G^{-1}G=I$ by the composition of two projected multiplications.

\subsection{Lower spectral bound} \label{sec:lower_spec_bound}
By Section~\ref{sec:pcg-main-result}, the eigenvalues $\{\lambda_i\}_i$ of $B_GM_G$ are real and positive, and $\kappasp(B_GM_G)$ is given by \eqref{eq:intro-kappasp}.
Moreover, $B_GM_G$ is self-adjoint in the $M_G$ inner product, and hence admits an eigenbasis $\{\mathbf u_i\}_i$ orthonormal with respect to the $M_G$ inner product. For any $\mathbf v = \sum_i c_i \mathbf u_i$,
\begin{equation}
    \mathbf v^T M_G B_G M_G \mathbf v = \sum_{i,j} c_i c_j \mathbf u_i^T M_G B_G M_G \mathbf u_j = \sum_{i,j} \lambda_j c_i c_j \mathbf u_i^T M_G \mathbf u_j = \sum_j \lambda_j c_j^2, \label{eq:gen_ev}
\end{equation}
and $\mathbf v^T M_G \mathbf v = \sum_j c_j^2$, from which we can conclude
\begin{equation}\label{eq:min_ev}
\begin{aligned}
    \lambda_{\min}(B_G M_G)
    &= \inf_{\mathbf v \neq 0} \frac{\mathbf v^T M_G B_G M_G \mathbf v}{\mathbf v^T M_G \mathbf v} \\
    &= \inf_{\mathbf v \neq 0} \frac{\mathbf v^T M_G \widehat{M}^{-1} M_{G^{-1}} \widehat{M}^{-1} M_G \mathbf v}{\mathbf v^T M_G \mathbf v}
     = \inf_{v_h\neq 0} \frac{\|T_G v_h\|_{G^{-1}}^2}{\|v_h\|_G^2},
\end{aligned}
\end{equation}
where we have used that $\widehat{M}^{-1} M_G \mathbf v$ is the coefficient vector of $T_G v_h$.
\begin{lemma}[Sharp lower spectral bound]
\label{lem:lower-bound}
Every eigenvalue of $B_GM_G$ satisfies $\lambda_i\ge1$.
\end{lemma}
\begin{proof}
For $v_h\in\widehat V_h$, orthogonality of $\widehat\Pi_h$ and the Cauchy--Schwarz inequality give
\begin{align*}
    \|v_h\|_G^2&=(v_h,Gv_h)=(v_h,\widehat\Pi_h(Gv_h))
    =(G^{1/2}v_h,G^{-1/2}T_Gv_h) \\
    &\leq \|G^{1/2}v_h\| \|G^{-1/2}T_Gv_h\| = \|v_h\|_G \|T_G v_h\|_{G^{-1}}.
\end{align*}
Hence $\|T_G v_h\|_{G^{-1}} \geq \|v_h\|_G$. By \eqref{eq:min_ev}, $\lambda_{\min}(B_G M_G) \geq 1$.
\end{proof}
This estimate is sharp in the sense that $\lambda=1$ can be attained, for example for $G=\alpha I$ with constant $\alpha>0$, and more generally whenever there exists a $v_h \in \widehat{V}_h$, $v_h\neq 0$, with $G v_h \in \widehat{V}_h$. The bound requires no approximation property of $\widehat{V}_h$ and applies to both scalar and matrix-valued weights.
\begin{remark}
The lower bound is equivalent to $B_G^{-1}\preceq M_G$: the weight-adjusted quadratic form is bounded above by the weighted mass form.
\end{remark}

\subsection{Upper spectral bound}
\label{sec:upper_spec_bound}
We first derive a dual variational characterization of $B_G^{-1}$. Because $B_G$ is SPD, for any vectors $\mathbf v, \mathbf x$, $\mathbf x\neq0$, we have
\[
    |\mathbf v^T \mathbf x| = |\mathbf v^T B_G^{-1} B_G \mathbf x| = |(\mathbf v, B_G \mathbf x)_{B_G^{-1}}| \leq \| \mathbf v \|_{B_G^{-1}} \| B_G \mathbf x \|_{B_G^{-1}} = \| \mathbf v \|_{B_G^{-1}} \| \mathbf x \|_{B_G},
\]
where we have used the notation $\|\mathbf x\|_A^2 = (\mathbf x, \mathbf x)_A = \mathbf x^T A \mathbf x$ for a general SPD matrix $A$, not to be confused with the function norm $\|v_h\|_G$ for which $\|v_h\|_G^2 = \mathbf v^T M_G \mathbf v$. In particular,
$(\mathbf v^T \mathbf x)^2/(\mathbf x^T B_G \mathbf x) \leq \mathbf v^T B_G^{-1} \mathbf v$.
For $\mathbf v\ne0$, equality is obtained for $\mathbf x=B_G^{-1}\mathbf v$. The case $\mathbf v=0$ is immediate. Hence
\begin{equation}
    \label{eq:dual-characterization}
    \mathbf v^T B_G^{-1} \mathbf v = \sup_{\mathbf x \neq 0} \frac{(\mathbf v^T \mathbf x)^2}{\mathbf x^T B_G \mathbf x} = \sup_{\mathbf w \neq 0} \frac{(\mathbf v^T \widehat{M} \mathbf w)^2}{(\widehat{M}\mathbf w)^T B_G \widehat{M}\mathbf w} = \sup_{w_h \neq 0} \frac{(v_h, w_h)^2}{\|w_h\|_{G^{-1}}^2},
\end{equation}
where we have substituted $\mathbf x = \widehat{M} \mathbf w$, used $\widehat{M} B_G \widehat{M}=M_{G^{-1}}$, and identified $\mathbf v$ and $\mathbf w$ with $v_h,w_h\in\widehat{V}_h$. 

\begin{theorem}[General weight-adjusted spectral bounds]
\label{thm:general-spectral-window}
Under \eqref{eq:G-ellipticity},
\begin{equation}
\label{eq:general-window}
\begin{aligned}
    1\le \lambda_i(B_GM_G)
    &\le\frac{(g_{\min}+g_{\max})^2}{4g_{\min}g_{\max}}
      =1+\frac{(g_{\max}-g_{\min})^2}{4g_{\min}g_{\max}},\\
    \kappasp(B_GM_G)
    &\le1+\frac{(g_{\max}-g_{\min})^2}{4g_{\min}g_{\max}}.
\end{aligned}
\end{equation}
\end{theorem}
\begin{proof}
The lower bound is Lemma~\ref{lem:lower-bound}. For the upper bound, every eigenvalue $t$ of $G$ satisfies $(t-g_{\min})(g_{\max}-t)\ge0$, or equivalently $t+g_{\min}g_{\max}/t\le g_{\min}+g_{\max}$. Thus $G+g_{\min}g_{\max}G^{-1}\preceq(g_{\min}+g_{\max})I$.
Taking the inner product with any $0\ne v_h\in\widehat V_h$ and integrating gives $\|v_h\|_G^2+g_{\min}g_{\max}\|v_h\|_{G^{-1}}^2\le(g_{\min}+g_{\max})\|v_h\|^2$.
The arithmetic--geometric mean inequality and the preceding bound give
\[
\begin{aligned}
    4g_{\min}g_{\max}\|v_h\|_G^2\|v_h\|_{G^{-1}}^2
    &\le\bigl(\|v_h\|_G^2+g_{\min}g_{\max}\|v_h\|_{G^{-1}}^2\bigr)^2\\
    &\le(g_{\min}+g_{\max})^2\|v_h\|^4.
\end{aligned}
\]
Now choose $w_h=v_h$ in \eqref{eq:dual-characterization}:
\[
    \mathbf v^TB_G^{-1}\mathbf v
    \ge \frac{\|v_h\|^4}{\|v_h\|_{G^{-1}}^2}
    \ge \frac{4g_{\min}g_{\max}}{(g_{\min}+g_{\max})^2}\|v_h\|_G^2
    = \frac{4g_{\min}g_{\max}}{(g_{\min}+g_{\max})^2}\mathbf v^TM_G\mathbf v.
\]
Since $B_GM_G\mathbf u_i=\lambda_i\mathbf u_i$, we have $B_G^{-1}\mathbf u_i=\lambda_i^{-1}M_G\mathbf u_i$. Using also the normalization $\mathbf u_i^TM_G\mathbf u_i=1$, we find
\[
    \lambda_i^{-1}
    =\mathbf u_i^TB_G^{-1}\mathbf u_i
    \ge\frac{4g_{\min}g_{\max}}{(g_{\min}+g_{\max})^2}\mathbf u_i^TM_G\mathbf u_i
    =\frac{4g_{\min}g_{\max}}{(g_{\min}+g_{\max})^2},
\]
hence $\lambda_i\le(g_{\min}+g_{\max})^2/(4g_{\min}g_{\max})$ for all eigenvalues of $B_GM_G$. The bound on the condition number follows immediately from the eigenvalue bounds and definition \eqref{eq:intro-kappasp}.
\end{proof}
The bounds $g_{\min}\widehat M\preceq M_G\preceq g_{\max}\widehat M$ and $g_{\min}\widehat M\preceq B_G^{-1}\preceq g_{\max}\widehat M$, the latter being the norm equivalence of \cite{chan2017heterogeneous,chan2018matrixweights}, give $g_{\min}/g_{\max}\le\lambda_i(B_GM_G)\le g_{\max}/g_{\min}$, which Lemma~\ref{lem:lower-bound} and Theorem~\ref{thm:general-spectral-window} sharpen. The lower bound is attained whenever $G v_h\in\widehat V_h$ for some $v_h\ne0$, and the upper bound, the ratio of the arithmetic and harmonic means of $g_{\min}$ and $g_{\max}$, is attained in Example~\ref{ex:mixed-component-defect}. The product inequality in the proof is the classical Kantorovich inequality \cite{kantorovich1948functional}; see also \citep[equation~(1.1)]{lin2013operator}. Like Lemma~\ref{lem:lower-bound}, the theorem needs no spline, de Rham, or approximation hypothesis, so the bounds hold independently of the mesh. The upper bound tends to one quadratically as $g_{\max}/g_{\min}\to1$.

\subsection{Convergence of the eigenvalues to one}
\label{sec:multiplier-convergence}
The Rayleigh quotient in \eqref{eq:min_ev} also characterizes the largest eigenvalue: for $0\ne v_h\in\widehat V_h$, define
\begin{equation}
\label{eq:weighted-rayleigh-quotient}
    \mathcal Q_h(v_h):=\frac{\|T_Gv_h\|_{G^{-1}}^2}{\|v_h\|_G^2},
    \qquad
    \lambda_{\max}(B_GM_G)=\sup_{0\ne v_h\in\widehat V_h}\mathcal Q_h(v_h).
\end{equation}
Writing the coefficient vector of $v_h$ as $\mathbf v=\sum_i c_i\mathbf u_i$, \eqref{eq:gen_ev} gives
\[
    \mathcal Q_h(v_h)=\frac{\sum_i\lambda_i c_i^2}{\sum_i c_i^2}
    \le\lambda_{\max}(B_GM_G),
\]
with equality when $\mathbf v$ is an eigenvector corresponding to $\lambda_{\max}$.
Recall the multiplier defect $\delta_h(G)$ of \eqref{eq:delta}.

\begin{theorem}[Eigenvalue bound via the multiplier defect]
\label{thm:clustering}
Under \eqref{eq:G-ellipticity},
\begin{equation}
\label{eq:clustering-window}
    1\le\lambda_i(B_GM_G)
    \le 1+\frac{\delta_h(G)^2}{g_{\min}^2}.
\end{equation}
The same upper bound holds for $\kappasp(B_GM_G)$. In particular, $\delta_h(G)\to0$ implies $\kappasp(B_GM_G)\to1$.
\end{theorem}

\begin{proof}
For $0\ne v_h\in\widehat V_h$, set $r_h=(I-\widehat\Pi_h)Gv_h$, so that $T_Gv_h=Gv_h-r_h$. Orthogonality of $\widehat\Pi_h$ gives $(v_h,r_h)=0$. Using $G^{-1}Gv_h=v_h$ and $\|Gv_h\|_{G^{-1}}^2=(v_h,Gv_h)=\|v_h\|_G^2$, expansion in the reciprocal weighted norm gives
\[
\begin{aligned}
    \|T_Gv_h\|_{G^{-1}}^2
    &=\|Gv_h\|_{G^{-1}}^2-2(G^{-1}Gv_h,r_h)+\|r_h\|_{G^{-1}}^2\\
    &=\|v_h\|_G^2+\|r_h\|_{G^{-1}}^2.
\end{aligned}
\]
Dividing by $\|v_h\|_G^2$ yields the identity
\begin{equation}
\label{eq:rayleigh-residual-identity}
    \mathcal Q_h(v_h)-1
    =\frac{\|(I-\widehat\Pi_h)Gv_h\|_{G^{-1}}^2}{\|v_h\|_G^2}.
\end{equation}
By \eqref{eq:G-ellipticity}, $\|r_h\|_{G^{-1}}^2\le g_{\min}^{-1}\|r_h\|^2$ and $\|v_h\|_G^2\ge g_{\min}\|v_h\|^2$. Since $\widehat\Pi_hGv_h$ is the $L^2$-best approximation of $Gv_h$ in $\widehat V_h$, definition \eqref{eq:delta} gives
\[
    0\le\mathcal Q_h(v_h)-1
    \le\frac{\|r_h\|^2}{g_{\min}^2\|v_h\|^2}
    \le\frac{\delta_h(G)^2}{g_{\min}^2}.
\]
Taking the supremum in \eqref{eq:weighted-rayleigh-quotient} gives the upper spectral bound. Lemma~\ref{lem:lower-bound} gives the lower bound and $\kappasp(B_GM_G)\le\lambda_{\max}(B_GM_G)$.
\end{proof}
The multiplier defect $\delta_h(G)$ measures how well the products $Gv_h$ can be approximated in $\widehat V_h$, uniformly over all $v_h\in\widehat V_h$. In the extreme case $\delta_h(G)=0$, that is, $G\widehat V_h\subseteq\widehat V_h$, Theorem~\ref{thm:clustering} gives $B_G=M_G^{-1}$. For tensor-product spline spaces with identical component spaces and smooth weights, we show in Section~\ref{sec:compatible-realization} and Appendix~\ref{app:spline-multiplier} that $\delta_h(G)=O(h)$ under fixed-degree quasi-uniform refinement, so that all eigenvalues of $B_GM_G$ converge to one at least quadratically in $h$. For mixed component spaces, the defect need not vanish (Section~\ref{sec:vector-regularity}). Theorem~\ref{thm:general-spectral-window} still bounds the full spectrum independently of the mesh, and Proposition~\ref{prop:regularity-rayleigh} shows that the supremum of $\mathcal Q_h$ over functions with a fixed relative $H^s$ bound converges to one at rate $O(h^{2s})$.

\section{Compatible spline spaces}
\label{sec:compatible-realization}

We now apply Section~\ref{sec:general-wam} to the spaces of a mapped spline de Rham sequence: we specify the spaces, their weights and the complementary spaces, and then estimate the multiplier defect. Since physical and logical functions now appear side by side, logical functions again carry a hat.

\subsection{Spline de Rham sequences and their weights}
\label{sec:spline-spaces-weights}

Consider the de Rham sequence $H^1(\Omega)\xrightarrow{\nabla}H(\mathrm{curl};\Omega)\xrightarrow{\nabla\times}H(\mathrm{div};\Omega)\xrightarrow{\nabla\cdot}L^2(\Omega)$ on a domain $\Omega=F(\widehat\Omega)$, where $F:\widehat\Omega=(0,1)^3\to\Omega$ is an orientation-preserving diffeomorphism, with Jacobian matrix $A=DF$ and $J=\det A>0$. Conforming spline discretizations map a tensor-product spline de Rham sequence $\widehat V_h^0\to\widehat V_h^1\to\widehat V_h^2\to\widehat V_h^3$ on $\widehat\Omega$ \cite{buffa2010isogeometric,buffa2011isogeometric,buffa2014isogeometric} to a de Rham sequence $\{V_h^k\}_{k=0}^3$ on $\Omega$ using the Piola transforms,
\begin{equation}
\label{eq:intro-piola}
\begin{aligned}
    V_h^k&=\bigl\{u:\ u\circ F=P_k\widehat u,\ \widehat u\in\widehat V_h^k\bigr\},\\
    P_0&=1,\quad P_1=A^{-T},\quad P_2=J^{-1}A,\quad P_3=J^{-1}.
\end{aligned}
\end{equation}
The logical spaces are given explicitly in Appendix~\ref{app:mappings}. The knot vectors defining $\widehat V_h^0$ are open, with interior multiplicities at most their respective degrees. The spaces $\widehat V_h^0$ and $\widehat V_h^3$ are scalar tensor products of univariate spline spaces, whereas the three components of $\widehat V_h^1$ and $\widehat V_h^2$ use different tensor-product spaces, with different degrees in different directions. This difference will matter in Section~\ref{sec:spline-convergence}.

Let $\mathcal P_k\widehat u:=(P_k\widehat u)\circ F^{-1}$, so that $V_h^k=\mathcal P_k\widehat V_h^k$ by \eqref{eq:intro-piola}. These Piola transforms commute with the differential operators \cite{buffa2011isogeometric,buffa2014isogeometric},
\[
    \nabla\mathcal P_0=\mathcal P_1\widehat\nabla,
    \qquad
    \nabla\times\mathcal P_1=\mathcal P_2\,\widehat\nabla\times,
    \qquad
    \nabla\cdot\mathcal P_2=\mathcal P_3\,\widehat\nabla\cdot\,.
\]
This is the reason for their particular form: the logical spaces lie in $H^1(\widehat\Omega)$, $H(\mathrm{curl};\widehat\Omega)$, $H(\mathrm{div};\widehat\Omega)$ and $L^2(\widehat\Omega)$, and the mapped spaces again form a de Rham sequence, now on $\Omega$,
\begin{equation}
\label{eq:logical-derham}
\begin{array}{ccccccc}
    \widehat V_h^0 & \xrightarrow{\ \widehat\nabla\ } & \widehat V_h^1 & \xrightarrow{\ \widehat\nabla\times\ } & \widehat V_h^2 & \xrightarrow{\ \widehat\nabla\cdot\ } & \widehat V_h^3\\[2pt]
    \Big\downarrow{\scriptstyle\mathcal P_0} & & \Big\downarrow{\scriptstyle\mathcal P_1} & & \Big\downarrow{\scriptstyle\mathcal P_2} & & \Big\downarrow{\scriptstyle\mathcal P_3}\\[2pt]
    V_h^0 & \xrightarrow{\ \nabla\ } & V_h^1 & \xrightarrow{\ \nabla\times\ } & V_h^2 & \xrightarrow{\ \nabla\cdot\ } & V_h^3.
\end{array}
\end{equation}
The construction is the same in two dimensions; Appendix~\ref{app:mappings} lists the Piola matrices of the two-dimensional sequence used in Section~\ref{sec:numerics}.

Let $\Gamma_k$ be a symmetric, uniformly positive definite (SPD) material tensor on $\Omega$, scalar for $k=0,3$ (e.g.\ a density) and matrix-valued for $k=1,2$ (e.g.\ a permittivity or permeability), and equip $V_h^k$ with the weighted inner product $(u,v)_{\Gamma_k}:=\int_\Omega\Gamma_k u\cdot v\,dx$. For $u_h,v_h\in V_h^k$ with logical representatives $\widehat u_h,\widehat v_h\in\widehat V_h^k$, a change of variables gives
\begin{equation}
\label{eq:intro-G}
    \int_\Omega\Gamma_k u_h\cdot v_h\,dx
    =\int_{\widehat\Omega}G_k\widehat u_h\cdot\widehat v_h\,d\widehat x,
    \qquad
    G_k:=J\,P_k^T(\Gamma_k\circ F)P_k.
\end{equation}
The physical mass matrix of $V_h^k$ is therefore the weighted logical mass matrix $M_{G_k}$. Throughout, we assume that $F$ is continuously differentiable on the closure of $\widehat\Omega$ with $J>0$ there, and that $\Gamma_k$ is measurable and bounded. Then each $G_k$ satisfies \eqref{eq:G-ellipticity} with constants $g_{\min}$ and $g_{\max}$ that may depend on $k$, $F$, and $\Gamma_k$, so Section~\ref{sec:general-wam} applies with $\widehat V_h=\widehat V_h^k$ and $G=G_k$. For $\Gamma_k=I$ the weights are purely geometric: $J$, $JA^{-1}A^{-T}$, $J^{-1}A^TA$ and $J^{-1}$.

\subsection{Complementary spaces and the reciprocal weight}
\label{sec:complementary}
The weight-adjusted inverse $B_{G_k}$ arises when $V_h^k$ is paired with the complementary space obtained by mapping $\widehat V_h^k$ with the complementary Piola matrix,
\begin{equation}
\label{eq:intro-complementary}
    \widetilde P_k:=J^{-1}P_k^{-T},
    \qquad
    \widetilde V_h^k=\bigl\{\widetilde u:\ \widetilde u\circ F=\widetilde P_k\widehat u,\ \widehat u\in\widehat V_h^k\bigr\}.
\end{equation}
By \eqref{eq:intro-piola}, $\widetilde P_k=P_{3-k}$: the complementary space transforms like the spaces of form degree $3-k$, but uses the logical space $\widehat V_h^k$.\footnote{In two dimensions, with the sequence $H^1$--$H(\mathrm{curl})$--$L^2$, $\widetilde P_1=J^{-1}A$ is the $H(\mathrm{div})$ Piola matrix, so the complementary spaces transform like the rotated sequence $H^1$--$H(\mathrm{div})$--$L^2$.} The following two identities explain why this construction is natural. Equipping $\widetilde V_h^k$ with the reciprocal material tensor $\Gamma_k^{-1}$ yields the weight
\begin{equation}
\label{eq:intro-reciprocal}
    J\,\widetilde P_k^T(\Gamma_k^{-1}\circ F)\widetilde P_k
    =J^{-1}P_k^{-1}(\Gamma_k\circ F)^{-1}P_k^{-T}
    =G_k^{-1}.
\end{equation}
Moreover, the identity $J\,P_k^T\widetilde P_k=I$, the vector-proxy form of the wedge-product pullback invariance, shows that the pairing between $V_h^k$ and $\widetilde V_h^k$ is independent of the geometry:
\begin{equation}
\label{eq:intro-pairing}
    \int_\Omega u_h\cdot\widetilde v_h\,dx
    =\int_{\widehat\Omega}P_k\widehat u_h\cdot\widetilde P_k\widehat v_h\,J\,d\widehat x
    =\int_{\widehat\Omega}\widehat u_h\cdot\widehat v_h\,d\widehat x.
\end{equation}
Thus the pairing matrix is $\widehat M$ and the complementary weighted mass matrix is $M_{G_k^{-1}}$. The WHAM preconditioner $B_{G_k}=\widehat M^{-1}M_{G_k^{-1}}\widehat M^{-1}$ therefore needs only $\widehat M$, which is inverted by univariate solves (Section~\ref{sec:implementation}), and the mass matrix of $\widetilde V_h^k$, which can be assembled from the logical basis of $\widehat V_h^k$ mapped with $\widetilde P_k$ and $\Gamma_k^{-1}$, or directly with the logical weight $G_k^{-1}$. For this pairing, the composition of the two discrete Hodge stars has the matrix $B_{G_k}M_{G_k}$ (Appendix~\ref{app:hodge}). By Theorem~\ref{thm:general-spectral-window}, for each $k$ the eigenvalues of $B_{G_k}M_{G_k}$ lie between one and $(g_{\min}+g_{\max})^2/(4g_{\min}g_{\max})$, independently of the mesh.

\subsection{Convergence of the eigenvalues for spline spaces}
\label{sec:spline-convergence}

By Theorem~\ref{thm:clustering}, the eigenvalues of $B_{G_k}M_{G_k}$ converge to one if the multiplier defect $\delta_h(G_k)$ converges to zero. For scalar tensor-product spline spaces this follows from a superapproximation property: for a smooth function $g$ and a spline $v_h$, the product $gv_h$ is in general not a spline, but it can be approximated in the spline space up to an error $Ch\|v_h\|$, uniformly in $v_h$. Ordinary approximation estimates do not give this, since they involve derivatives of $gv_h$, and the derivatives of $v_h$ can grow like $h^{-1}$. Related finite-element superapproximation estimates are given in \cite{brenner2020general}; for completeness, we prove the spline version in Appendix~\ref{app:spline-multiplier}.

\begin{proposition}[Spline superapproximation]
\label{prop:spline-multiplier}
Let $S_h$ be a tensor-product spline space of fixed degree on a mesh of $\widehat\Omega$ with mesh size $h$ from a quasi-uniform family, and let $g\in W^{1,\infty}(\widehat\Omega)$. Then
\begin{equation}
\label{eq:spline-multiplier}
    \dist_{L^2}(g\widehat v_h,S_h)\le C_g\,h\,\|\widehat v_h\|
    \qquad\forall\,\widehat v_h\in S_h,
\end{equation}
where $C_g$ depends on $g$, the degree and the quasi-uniformity of the family, but not on $h$.
\end{proposition}

\begin{corollary}[Quadratic convergence for spline spaces with identical components]
\label{cor:spline-convergence}
Let $S_h$ be as in Proposition~\ref{prop:spline-multiplier} and set $\widehat V_h=[S_h]^m$. Let $G\in W^{1,\infty}(\widehat\Omega;\R^{m\times m})$ satisfy \eqref{eq:G-ellipticity}. Then $\delta_h(G)\le Ch$, and
\[
    1\le\lambda_i(B_GM_G)\le1+\frac{C^2}{g_{\min}^2}h^2,
    \qquad
    \kappasp(B_GM_G)\le1+\frac{C^2}{g_{\min}^2}h^2,
\]
with $C$ independent of $h$.
\end{corollary}
\begin{proof}
For $\widehat v_h\in[S_h]^m$, the $i$th component of $G\widehat v_h$ is $\sum_jG_{ij}(\widehat v_h)_j$, with $(\widehat v_h)_j\in S_h$. Since the distance to a linear space is subadditive, Proposition~\ref{prop:spline-multiplier} gives
\[
    \dist_{L^2}\bigl((G\widehat v_h)_i,S_h\bigr)
    \le\sum_{j=1}^m\dist_{L^2}\bigl(G_{ij}(\widehat v_h)_j,S_h\bigr)
    \le h\sum_{j=1}^mC_{G_{ij}}\|(\widehat v_h)_j\|.
\]
Squaring, summing over $i$ and applying the Cauchy--Schwarz inequality yields $\dist_{L^2}(G\widehat v_h,[S_h]^m)\le Ch\|\widehat v_h\|$ with $C^2=\sum_{i,j}C_{G_{ij}}^2$, that is, $\delta_h(G)\le Ch$. The eigenvalue bounds follow from Theorem~\ref{thm:clustering}, and the bound on $\kappasp$ from $\lambda_{\min}\ge1$.
\end{proof}

The same conclusion holds for $\widehat V_h=\prod_i S_{h,i}$ when each $S_{h,i}$ satisfies Proposition~\ref{prop:spline-multiplier} and the logical weight is diagonal, $G=\operatorname{diag}(g_i)$, with $g_i\in W^{1,\infty}$ and \eqref{eq:G-ellipticity}. Indeed,
\[
    \dist_{L^2}(G\widehat v_h,\widehat V_h)^2
    =\sum_i\dist_{L^2}\bigl(g_i(\widehat v_h)_i,S_{h,i}\bigr)^2
    \le C^2h^2\|\widehat v_h\|^2.
\]
Thus $\delta_h(G)\le Ch$ and Theorem~\ref{thm:clustering} again gives quadratic spectral convergence, even if the component spaces differ. The diagonal condition concerns $G_k$. A diagonal physical material tensor $\Gamma_k$ need not produce a diagonal logical weight because of the Piola factors.

For $k=0,3$, the spaces $\widehat V_h^k$ are scalar tensor-product spline spaces. If in addition $F\in W^{2,\infty}$ and $\Gamma_k\circ F\in W^{1,\infty}$, then $G_k\in W^{1,\infty}$, and Corollary~\ref{cor:spline-convergence} shows that the eigenvalues of $B_{G_k}M_{G_k}$ converge to one at least quadratically in $h$.

For $k=1,2$, the components of $\widehat V_h^k$ use different spline spaces, so Corollary~\ref{cor:spline-convergence} does not apply directly. For a general full weight $G_k$, each off-diagonal product $(G_k)_{ij}(\widehat v_h)_j$, $i\ne j$, must be approximated in the $i$th component space, while $(\widehat v_h)_j$ belongs to the $j$th. As Example~\ref{ex:mixed-component-defect} shows, this can prevent $\delta_h(G_k)$ from tending to zero, even for a constant weight, and only the mesh-independent bounds of Theorem~\ref{thm:general-spectral-window} remain. In our experiments, the condition numbers for these spaces do not decrease under mesh refinement (Section~\ref{sec:numerics}), yet these are the spaces in which $B_{G_k}$ improves most over the other tested preconditioners.

\subsection{Mixed component spaces and regularity-dependent bounds}
\label{sec:vector-regularity}

Multiplication by a full matrix weight can leave a nonvanishing multiplier defect in mixed component spaces. The following example identifies functions with variation on the mesh scale that cause this obstruction.

\begin{example}[A persistent multiplier defect]
\label{ex:mixed-component-defect}
Let $S_h=S_p(\Xi)$ be an unconstrained open-knot spline space of fixed degree $p\ge1$ on a quasi-uniform mesh of $(0,1)$, with interior multiplicities at most $p$, and let $D_h=D_p(\Xi)$ be the derivative space from Appendix~\ref{app:mappings}. Constants form the kernel of differentiation, so $\dim S_h'=\dim S_h-1$. Since $S_h'\subseteq D_h$ and $\dim D_h=\dim S_h-1$, we have $S_h'=D_h$. Orthogonality to $D_h$ imposes at most $\dim D_h$ conditions on $S_h$, so there is $\widehat w_h\in S_h\cap D_h^\perp$ with $\|\widehat w_h\|=1$.

Let $S_{p-1,h}^{\max}$ be the maximally smooth degree-$(p-1)$ spline space on the distinct breakpoints of $D_h$. Repeated interior knots in $D_h$ allow lower continuity, so $S_{p-1,h}^{\max}\subseteq D_h$. Applying \citep[Theorem~3]{sande2020explicit} to $\widehat w_h\in H^1(0,1)$ in the maximally smooth case, with degree $p-1\ge0$ and approximation order $r=1$, gives $\dist_{L^2}(\widehat w_h,S_{p-1,h}^{\max})\le(h/\pi)\|\widehat w_h'\|$.
Since $\widehat w_h\perp D_h$ and $\|\widehat w_h\|=1$, we have
\[
    1=\dist_{L^2}(\widehat w_h,D_h)
    \le\dist_{L^2}(\widehat w_h,S_{p-1,h}^{\max})
    \le\frac{h}{\pi}\|\widehat w_h'\|.
\]
For the inverse estimate, scaling to each knot span $I$ gives $\|\widehat w_h'\|_{L^2(I)}\le C_p|I|^{-1}\|\widehat w_h\|_{L^2(I)}$. Summing and using quasi-uniformity gives $\|\widehat w_h'\|\le C_{\mathrm{inv}}h^{-1}$, with $C_{\mathrm{inv}}$ independent of $h$. Hence $\pi h^{-1}\le\|\widehat w_h'\|\le C_{\mathrm{inv}}h^{-1}$, so $\widehat w_h$ varies on the mesh scale.

On the unit square, take such spaces in each coordinate and consider
\[
    \widehat V_h=(D_x\otimes S_y)\times(S_x\otimes D_y),
    \qquad
    G=\begin{pmatrix}1&c\\c&1\end{pmatrix},
    \qquad 0<|c|<1.
\]
Take $\widehat w_h\in S_x\cap D_x^\perp$ and set $\widehat v_h=(0,\widehat w_h(\widehat x_1))$. Constants belong to both spaces in the second coordinate, so $\widehat v_h\in\widehat V_h$ and $\|\widehat v_h\|=1$. Componentwise orthogonal projection gives $\widehat\Pi_hG\widehat v_h=\widehat v_h$ and $(I-\widehat\Pi_h)G\widehat v_h=(c\widehat w_h,0)$, hence $\delta_h(G)\ge|c|$. Conversely, $I-\widehat\Pi_h$ annihilates $\widehat V_h$ and is an $L^2$ contraction. Since $\|G-I\|_2=|c|$, for every $\widehat z_h\in\widehat V_h$,
\[
    \|(I-\widehat\Pi_h)G\widehat z_h\|
    =\|(I-\widehat\Pi_h)(G-I)\widehat z_h\|
    \le |c|\|\widehat z_h\|.
\]
Therefore $\delta_h(G)=|c|$ on every mesh, for every fixed degree. Moreover,
\[
    T_{G^{-1}}T_G\widehat v_h
    =\frac{\widehat\Pi_h(-c\widehat w_h,\widehat w_h)}{1-c^2}
    =\frac{\widehat v_h}{1-c^2}.
\]
Constant vector fields give eigenvalue one. Since $g_{\min}=1-|c|$ and $g_{\max}=1+|c|$, the upper bound of Theorem~\ref{thm:general-spectral-window} equals $1/(1-c^2)$, and together with Lemma~\ref{lem:lower-bound} we obtain $\lambda_{\min}(B_GM_G)=1$ and $\lambda_{\max}(B_GM_G)=\kappasp(B_GM_G)=1/(1-c^2)$. Thus the example also attains the upper bound of Theorem~\ref{thm:general-spectral-window}. It is realized physically by the identity geometry with the constant material tensor $\Gamma=G$. The same construction applies to the three-dimensional spaces $\widehat V_h^1$ and $\widehat V_h^2$ of Appendix~\ref{app:mappings}, with $c$ coupling the first two components and $\widehat v_h=(0,\widehat w_h(\widehat x_1),0)$ or $\widehat v_h=(\widehat w_h(\widehat x_1),0,0)$, respectively.\qed
\end{example}

The function $\widehat w_h$ in Example~\ref{ex:mixed-component-defect} varies on the mesh scale. Ordinary approximation gives a positive result when the Sobolev norm of the discrete function is bounded uniformly relative to its $L^2$ norm. We use the Rayleigh quotient $\mathcal Q_h$ from \eqref{eq:weighted-rayleigh-quotient}. For the proposition below, let $\widehat\Omega=(0,1)^d$, take all norms on this cube, and interpret $H^s$ componentwise.

\begin{proposition}[Regularity-dependent Rayleigh bound]
\label{prop:regularity-rayleigh}
Let $\widehat V_h$ be an unconstrained product of tensor-product spline spaces of fixed degrees on a quasi-uniform mesh family. Fix $s>0$, and assume each component has degree at least $\lceil s\rceil-1$ in every coordinate direction. Let $G\in W^{\lceil s\rceil,\infty}(\widehat\Omega;\R^{m\times m})$ satisfy \eqref{eq:G-ellipticity}. For any fixed $L>0$, independent of $h$, the following bound holds whenever the set in the supremum is nonempty:
\begin{equation}
\label{eq:regularity-rayleigh-bound}
    1\le
    \sup_{\substack{
        0\ne\widehat v_h\in\widehat V_h\cap[H^s(\widehat\Omega)]^m\\
        \|\widehat v_h\|_{H^s}\le L\|\widehat v_h\|}}
        \mathcal Q_h(\widehat v_h)
    \le 1+\frac{C^2L^2}{g_{\min}^2}h^{2s}.
\end{equation}
Here $C$ depends on $s$, $G$, the spline degrees and mesh quasi-uniformity, but not on $h$, $L$, or the function in the supremum.
\end{proposition}
\begin{proof}
Put $r=\lceil s\rceil$. For each integer $1\le j\le r$, the degree assumption and the spline approximation estimate give
\begin{equation}
\label{eq:integer-spline-approximation}
    \|(I-\widehat\Pi_h)f\|
    =\inf_{\widehat z_h\in\widehat V_h}\|f-\widehat z_h\|
    \le C_{\mathrm{app},j}h^j\|f\|_{H^j},
    \qquad f\in[H^j(\widehat\Omega)]^m.
\end{equation}
The estimate applies componentwise \citep[Corollary~5]{sande2020explicit}. Each component contains the maximally smooth tensor-product spline space of the same degrees on the same breakpoints, so the estimate also holds for arbitrary allowed interior multiplicities. The constant $C_{\mathrm{app},j}$ is independent of $h$.

Since $G\in W^{r,\infty}$, the product rule gives $\|Gf\|_{H^j}\le C_{G,j}\|f\|_{H^j}$, with $C_{G,j}$ independent of $h$. Applying \eqref{eq:integer-spline-approximation} to $Gf$ yields
\begin{equation}
\label{eq:integer-weighted-residual}
    \|(I-\widehat\Pi_h)Gf\|
    \le C_jh^j\|f\|_{H^j},
    \qquad C_j=C_{\mathrm{app},j}C_{G,j},\quad 1\le j\le r.
\end{equation}
At the $L^2$ endpoint, the contraction property of $I-\widehat\Pi_h$ and ellipticity give
\begin{equation}
\label{eq:l2-weighted-residual}
    \|(I-\widehat\Pi_h)Gf\|
    \le\|Gf\|\le g_{\max}\|f\|,
    \qquad f\in L^2(\widehat\Omega;\R^m).
\end{equation}
If $s=r$ is an integer, \eqref{eq:integer-weighted-residual} already gives the required estimate.

For noninteger $s$, set $j=\lfloor s\rfloor$ and $\theta=s-j\in(0,1)$, so that $r=j+1$. On the fixed cube, real interpolation gives $[H^j(\widehat\Omega),H^{j+1}(\widehat\Omega)]_{\theta,2}=H^s(\widehat\Omega)$ with equivalent norms \citep[Remark~2.20]{ern2021finite}, applied componentwise. The residual operator satisfies the bounds above at orders $j$ and $j+1$. When $j=0$, the first bound is the $L^2$ estimate. Both endpoint maps take values in $L^2$, and real interpolation of $[L^2]^m$ with itself gives $[L^2]^m$ with an equivalent norm. Applying \citep[Theorem~A.27]{ern2021finite} therefore yields
\[
    \|(I-\widehat\Pi_h)Gf\|
    \le Ch^{(1-\theta)j+\theta(j+1)}\|f\|_{H^s}
    =Ch^s\|f\|_{H^s},
    \qquad f\in[H^s(\widehat\Omega)]^m,
\]
where $C$ is independent of $h$. This establishes the estimate for both integer and fractional $s$.

For any function in the supremum, the relative-regularity bound now gives
\[
    \|(I-\widehat\Pi_h)G\widehat v_h\|
    \le Ch^s\|\widehat v_h\|_{H^s}
    \le CLh^s\|\widehat v_h\|.
\]
Using the residual identity \eqref{eq:rayleigh-residual-identity} and ellipticity,
\[
    0\le\mathcal Q_h(\widehat v_h)-1
    \le\frac{\|(I-\widehat\Pi_h)G\widehat v_h\|^2}
                 {g_{\min}^2\|\widehat v_h\|^2}
    \le\frac{C^2L^2}{g_{\min}^2}h^{2s}.
\]
Taking the supremum proves \eqref{eq:regularity-rayleigh-bound}.
\end{proof}
\begin{remark}
\label{rem:rough-eigenvectors}
Under the assumptions of Proposition~\ref{prop:regularity-rayleigh}, fix $\varepsilon>0$, and let $P_{\varepsilon,h}$ be the $G$-orthogonal spectral projection onto the eigenspaces of $B_GM_G$ with eigenvalues at least $1+\varepsilon$. Since all eigenvalues are at least one, the estimate for each fixed $\widehat v_h$ in the proof of the proposition gives, for nonzero $\widehat v_h\in\widehat V_h\cap[H^s(\widehat\Omega)]^m$,
\[
    \frac{\|P_{\varepsilon,h}\widehat v_h\|_G^2}{\|\widehat v_h\|_G^2}
    \le \frac{\mathcal Q_h(\widehat v_h)-1}{\varepsilon}
    \le \frac{C^2h^{2s}}{\varepsilon g_{\min}^2}
    \frac{\|\widehat v_h\|_{H^s}^2}{\|\widehat v_h\|^2}.
\]
Thus, for functions with a uniformly bounded relative $H^s$ norm, the $G$-norm of the component in this spectral subspace, relative to the function's $G$-norm, converges to zero. In particular, an eigenvector $\widehat u_h\in[H^s]^m$ with eigenvalue at least $1+\varepsilon$ satisfies
\[
    \|\widehat u_h\|_{H^s}\ge\frac{\sqrt{\varepsilon}\,g_{\min}}{C}h^{-s}\|\widehat u_h\|.
\]
\end{remark}

Proposition~\ref{prop:regularity-rayleigh} extends Corollary~\ref{cor:spline-convergence} to differing component spaces under a uniform relative $H^s$ bound. Example~\ref{ex:mixed-component-defect} shows why this restriction matters: its projection residual remains $|c|$ on every mesh, so the example cannot satisfy such a bound for any admissible $s>0$.

\section{Implementation and computational cost}
\label{sec:implementation}

We now discuss the cost of setting up and applying $B_G=\widehat M^{-1}M_{G^{-1}}\widehat M^{-1}$ for tensor-product splines, and how the preconditioner is adapted to homogeneous boundary conditions.

\subsection{Computational cost}
\label{sec:cost}

For a scalar tensor-product spline space, the reference mass matrix is a Kronecker product of univariate mass matrices,
\begin{equation}
\label{eq:Mhat-kron}
    \widehat M=\widehat M_d\otimes\cdots\otimes\widehat M_1,
    \qquad
    \widehat M_\ell\in\R^{n_\ell\times n_\ell},
\end{equation}
where $n_\ell$ is the number of univariate basis functions in direction $\ell$. For $H(\mathrm{curl})$ and $H(\mathrm{div})$, $\widehat M$ is block diagonal with blocks of this form. Neither the geometry nor the material tensor enters $\widehat M$. Its inverse has the same Kronecker structure, so it can be applied by solving in each coordinate direction without forming the full inverse. Writing $N=n_1\cdots n_d$, direction $\ell$ requires $N/n_\ell$ solves with the univariate mass matrix. This matrix is banded with bandwidth $p_\ell$; its Cholesky factorization costs $O(n_\ell p_\ell^2)$, and each subsequent solve costs $O(n_\ell p_\ell)$ \cite[Section~4.3]{golub2013matrix}. Thus, after factorization, one application of $\widehat M^{-1}$ costs $O(N\sum_\ell p_\ell)$, or $O(Np)$ in fixed dimension with $p=\max_\ell p_\ell$.

The matrix $M_{G^{-1}}$ generally has no Kronecker structure and is applied rather than inverted. A degree-$p_\ell$ B-spline overlaps $2p_\ell+1$ B-splines in direction $\ell$, so each row has at most $\prod_\ell(2p_\ell+1)$ nonzero entries per vector component. A product with $M_{G^{-1}}$ therefore costs $O(N(2p+1)^d)$. For $d\ge2$, this dominates the two reference solves for sufficiently large degree. Since $M_{G^{-1}}$ and $M_G$ have the same basis-locality structure, one application of $B_G$ costs about as much as one product with $M_G$, that is, roughly as much as the rest of a PCG iteration.

The setup is dominated by the assembly of $M_{G^{-1}}$, which costs as much as the assembly of $M_G$. Per degree of freedom, element-by-element Gauss quadrature costs $O(p^{3d})$ \cite{BressanTakacs2019}. Sum factorization reduces this to $O(p^{2d+1})$ element by element \cite{antolin2015efficient} and $O(p^{d+2})$ globally \cite{BressanTakacs2019}. For maximally regular splines, weighted quadrature combined with sum factorization reduces the cost to $O(p^{d+1})$ \cite{calabro2017fast}, provided the number of elements in each direction is large relative to the degree. Matrix-free variants avoid assembly and apply $M_{G^{-1}}$ directly \cite{sangalli2018matrix,BressanTakacs2019}. In the reported PSYDAC experiments, global sum factorization \cite{BressanTakacs2019} is used in three dimensions and a standard element-by-element algorithm in two dimensions.

\subsection{Homogeneous boundary conditions}
\label{sec:bc}

Many applications impose homogeneous essential boundary conditions. For example, a perfectly conducting wall requires the tangential component of the electric field to vanish, as in the Maxwell problem of Section~\ref{sec:numerics}. The spaces $H^1_0(\Omega)$, $H_0(\mathrm{curl};\Omega)$, and $H_0(\mathrm{div};\Omega)$ have constrained spline counterparts $V_{h,0}^k\subset V_h^k$ \cite{buffa2011isogeometric,buffa2014isogeometric}. Because open-knot B-splines are interpolatory at the endpoints, these conditions are imposed by setting the coefficients of basis functions with nonvanishing boundary traces to zero. Let $I_0$ be the diagonal matrix with ones for the remaining, interior coefficients and zeros for the boundary coefficients.

Solves with the constrained mass matrix, the interior block $(M_G)_{00}$ of $M_G$, arise in explicit time stepping and in $L^2$ projections onto $V_{h,0}^k$. On the full coefficient vector, we solve with $M_{G,0}$ and precondition with $B_{G,0}$, given by its interior block and the identity on the boundary coefficients:
\[
    M_{G,0}:=I_0M_GI_0+(I-I_0),\qquad
    (B_{G,0})_{00}:=\widehat M_{00}^{-1}(M_{G^{-1}})_{00}\widehat M_{00}^{-1}.
\]
The constrained solve has right-hand side $I_0\mathbf b$. The matrix $M_{G,0}$ acts as $(M_G)_{00}$ on the interior coefficients and as the identity on the boundary coefficients, so the boundary coefficients of the solution vanish.
The preconditioner $B_{G,0}$ is the weight-adjusted inverse of Section~\ref{sec:general-wam} for the constrained space $\widehat V_{h,0}^k$, whose reference and weighted mass matrices are the interior blocks $\widehat M_{00}$ and $(M_G)_{00}$. Hence all results of Section~\ref{sec:general-wam} apply; in particular,
all eigenvalues of $B_{G,0}M_{G,0}$ lie between one and $(g_{\min}+g_{\max})^2/(4g_{\min}g_{\max})$. In general, $B_{G,0}$ differs from $I_0B_GI_0+(I-I_0)$, because the interior block of $\widehat M^{-1}$ need not equal the inverse of $\widehat M_{00}$. The interior coefficients form a tensor-product index set, so $\widehat M_{00}$ is again a Kronecker product of the interior blocks of the univariate mass matrices, and $B_{G,0}$ has the same tensor-product structure and comparable application cost as $B_G$. In PCG with an initial guess that satisfies the boundary conditions, all residuals have vanishing boundary coefficients, so only the interior block of the preconditioner matters.
In Section~\ref{sec:numerics}, we compare $B_{G,0}$ with the Jacobi, Kronecker and LST preconditioners for $M_{G,0}$; the latter two are adapted in the same way, by building them from $\widehat M_{00}$ and the diagonal of $(M_G)_{00}$.

\section{Numerical experiments}
\label{sec:numerics}
All experiments were implemented in PSYDAC \cite{Guclu2022} and run sequentially on a 13th Gen Intel Core i7-1355U processor with 32 GB of RAM, using Python 3.12, NumPy 2.5, and SciPy 1.17 with OpenBLAS.
PSYDAC\footnote{\url{https://github.com/pyccel/psydac}} is an open-source Python library for isogeometric analysis and finite element exterior calculus with tensor-product splines, with weak forms written in SymPDE\footnote{\url{https://github.com/pyccel/sympde}}. All matrices are assembled with PSYDAC's default Gauss--Legendre rule, which uses $q_\ell+1$ points per cell in direction $\ell$, where $q_\ell$ is the largest degree of the assembled space in that direction. This rule integrates the reference mass matrices $\widehat M$ exactly, while $M_{G_k}$ and $M_{G_k^{-1}}$ are approximated. At every quadrature node, $G_k$ (and hence $G_k^{-1}$) is SPD. Together with the positive quadrature weights, this gives the assembled matrices a discrete weighted inner product. Exactness on products in $\widehat V_h^k$ makes its unweighted inner product coincide with $L^2$ on that space. Thus Lemma~\ref{lem:lower-bound} and Theorem~\ref{thm:general-spectral-window} apply to the assembled matrices.
For $p=1$, the spaces $V_h^2$ in two and $V_h^3$ in three dimensions are piecewise constant and the rule has one point per cell, so that $M_{G_k}$ and $M_{G_k^{-1}}$ are diagonal and $B_{G_k}M_{G_k}=I$ exactly. Reported times in Section~\ref{sec:pcg} are wall-clock times averaged over repeated executions. Since timings vary between runs, we only draw conclusions from clear differences.

In the first three experiments, the material tensors are the identity, $\Gamma_k=I$, so the weights $G_k$ are purely geometric. We write $M^k=M_{G_k}$ 
for the mass matrix of $V_h^k$ and $B^k = B_{G_k}$ 
for the corresponding WHAM preconditioner. 
In two dimensions we use the sequence $H^1$--$H(\mathrm{curl})$--$L^2$, so that $k=0,1,2$. In three dimensions, $k=0,1,2,3$. The degree $p$ always refers to $V_h^0$ in each logical direction. The degrees of the other spaces follow from the de Rham sequence (Appendix~\ref{app:mappings}). For an unpreconditioned mass matrix $M^k$ we report the usual condition number $\kappa_2(M^k)$, and for a preconditioned mass matrix $B^k M^k$ the condition number $\kappasp(B^k M^k)$ of \eqref{eq:intro-kappasp}.
For $k>0$, the logical basis uses B-splines in directions of degree $p$ and M-splines in directions of degree $p-1$ (Appendix~\ref{app:mappings}). The condition number $\kappa_2(M^k)$ refers to the mapped basis, whereas preconditioned condition numbers are invariant under this diagonal scaling.

We first examine spectral behavior under mesh refinement and degree variation. Because improved conditioning need not translate to faster solves, we then compare condition numbers and PCG solve times with the Jacobi, Kronecker, and LST preconditioners. Finally, we study repeated constrained solves in a time-domain Maxwell problem with an anisotropic material tensor.

\subsection{Mapped geometries and spectral behavior}
\label{sec:spectral-behavior}
In the first experiment, we compute the condition numbers $\kappa_2(M^k)$ of the unpreconditioned and $\kappasp(B^kM^k)$ of the preconditioned mass matrices for all spaces of the two- and three-dimensional spline de Rham sequences, on the domains introduced below and for several mesh sizes and degrees.

\begin{figure}[tbp]
\centering
\includegraphics[width=.24\linewidth]{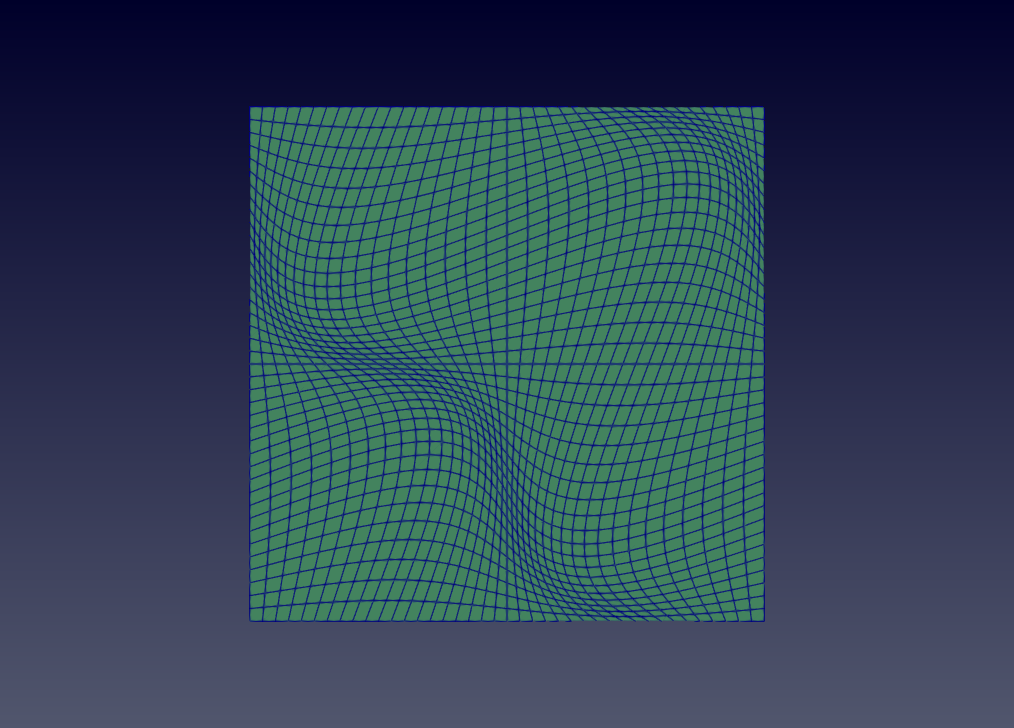}\hfill
\includegraphics[width=.24\linewidth]{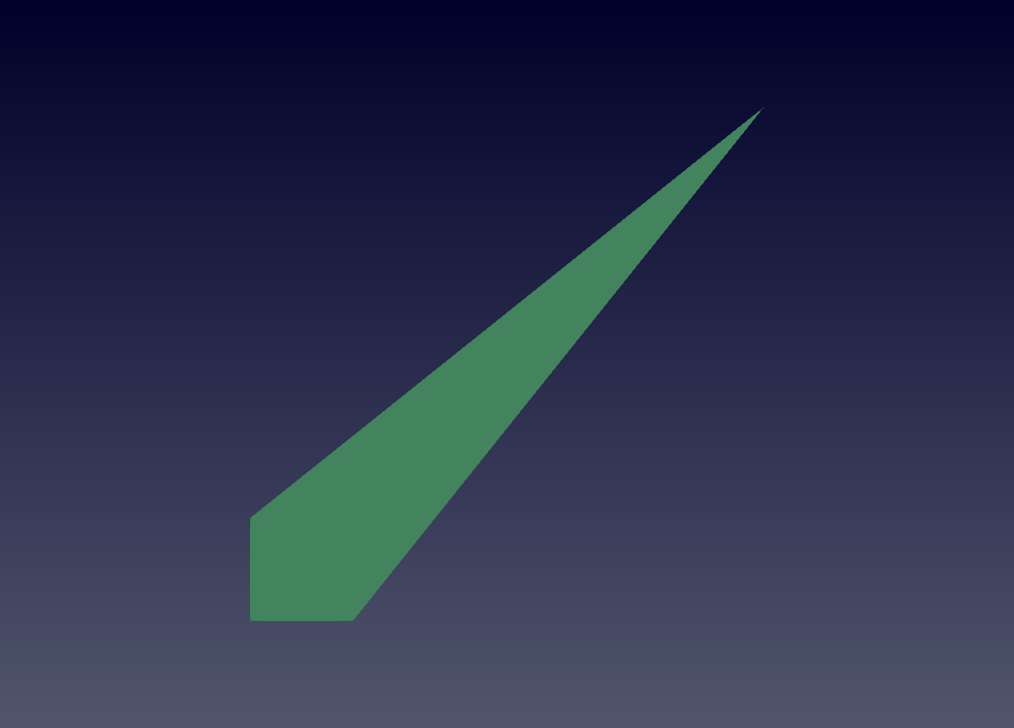}\hfill
\includegraphics[width=.24\linewidth]{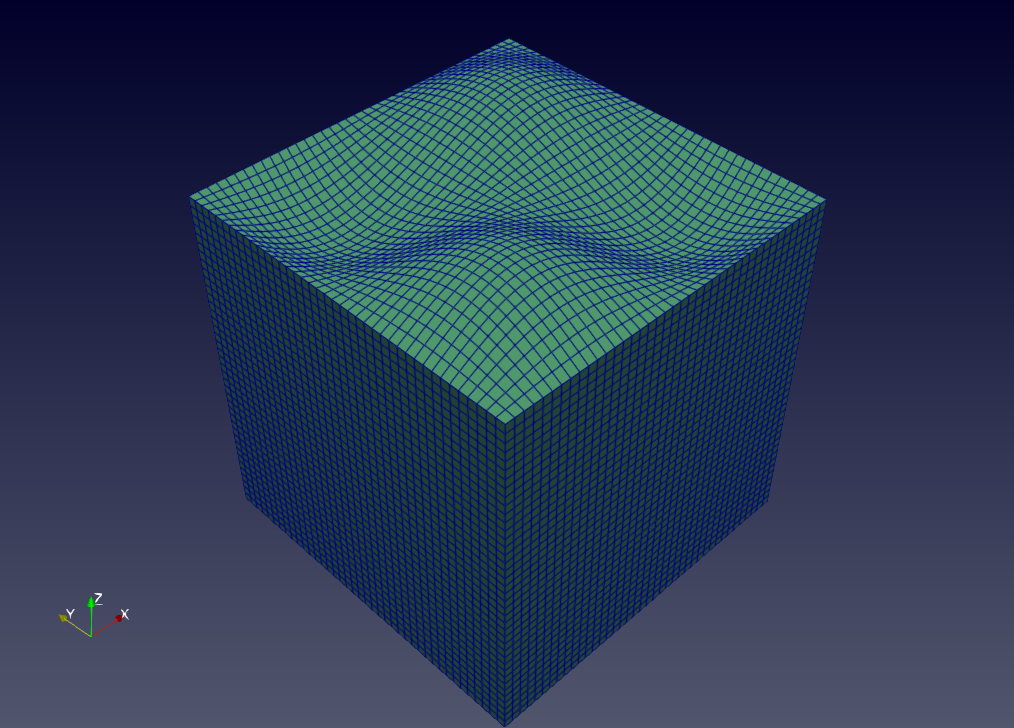}\hfill
\includegraphics[width=.24\linewidth]{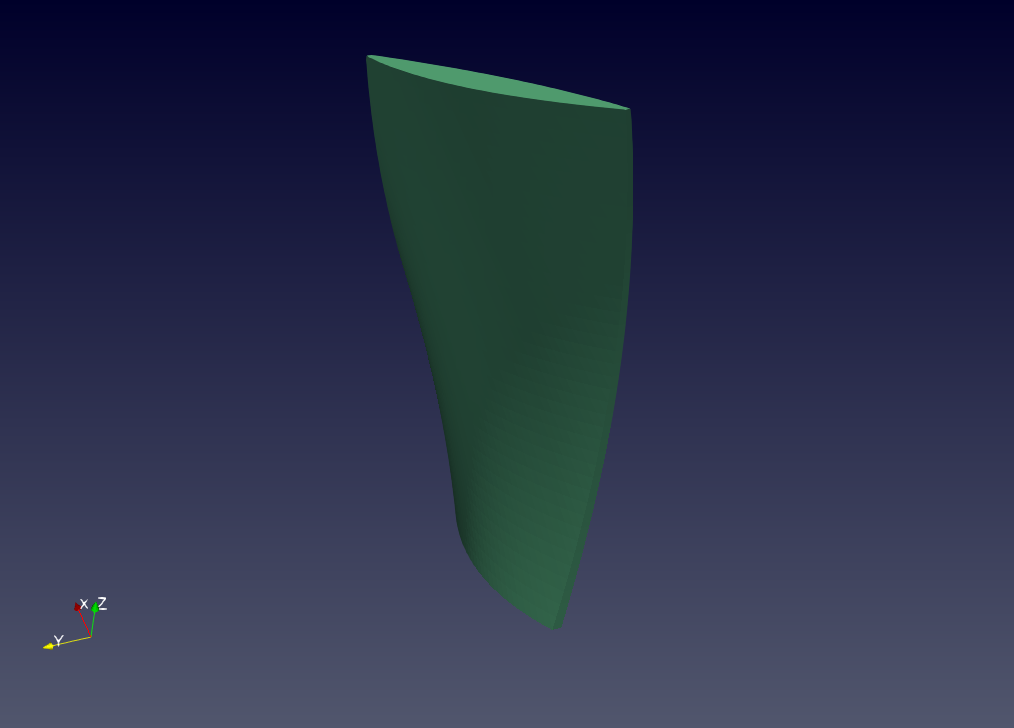}
\caption{Test domains, from left to right: the two-dimensional Colella and Kite domains and the three-dimensional extruded Colella and Blade domains. The Kite and Blade domains are more strongly distorted.}
\label{fig:domains}
\end{figure}

We use the following domains in this and the next two experiments; see Figure~\ref{fig:domains}. In two dimensions, we use the Colella map
\begin{equation}
\label{eq:colella-map}
F_{\mathrm C}(x_1,x_2)=
\begin{pmatrix}
 x_1+0.1\sin(2\pi(x_1-1/2))\sin(2\pi(x_2-1/2))\\
 x_2+0.1\sin(2\pi(x_1-1/2))\sin(2\pi(x_2-1/2))
\end{pmatrix},
\end{equation}
and the Kite map $F_{\mathrm K}(x_1,x_2)=(x_1+4x_1x_2,\,x_2+4x_1x_2)^T$. In three dimensions, we use the extruded Colella map $F_{\mathrm C,3}(x_1,x_2,x_3)=(F_{\mathrm C}(x_1,x_2),x_3)^T$ and the Blade map
\begin{align}
F_{\mathrm B,1}&=c_0(1-\tau x_3)(x_1-1/2)+A_bx_3(2-x_3),\qquad F_{\mathrm B,3}=H_bx_3,\\
F_{\mathrm B,2}&=c_0(1-\tau x_3)\bigl(4x_1(1-x_1)\eta_b
 +(2x_2-1)(4x_1(1-x_1)T_b+t_{\min})\bigr)\nonumber\\
&\quad +(s_0+(s_1-s_0)x_3)c_0(1-\tau x_3)(x_1-1/2)+B_bx_3^2,
\end{align}
with $c_0=1$, $\tau=0.55$, $\eta_b=0.06$, $T_b=0.16$, $t_{\min}=0.02$, $A_b=0.35$, $B_b=0.15$, $H_b=2.2$, $s_0=0$, and $s_1=1.6$.

\begin{figure}[htbp]
    \centering
    \includegraphics[width=.8\linewidth]{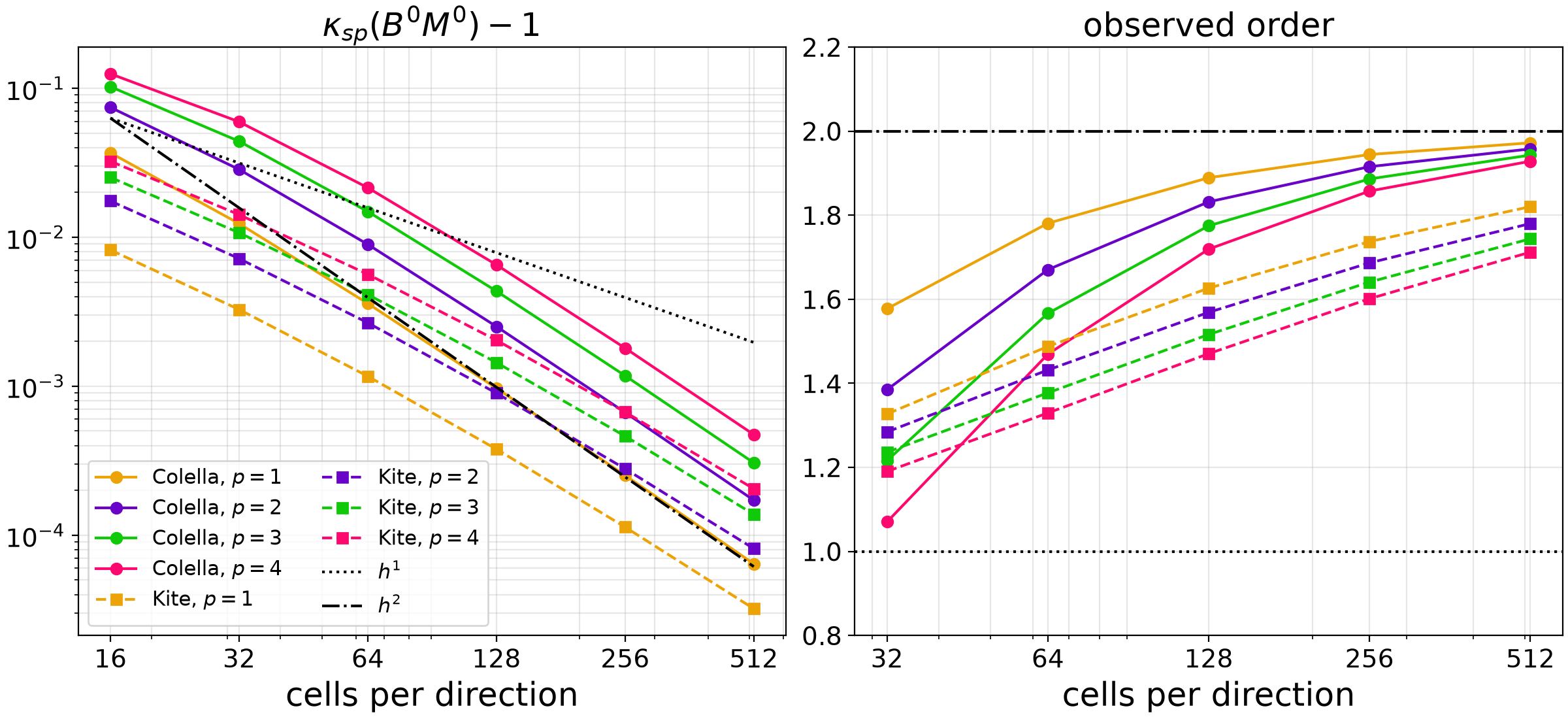}
    \caption{Left: $\kappasp(B^0M^0)-1$ for $V_h^0$ on the Colella (solid) and Kite (dashed) domains under mesh refinement, with reference slopes $h$ and $h^2$. Right: observed order of convergence between successive meshes. Since $\lambda_{\min}\ge1$, the condition number lies between $\lambda_{\max}(B^0M^0)/\rho$ and $\lambda_{\max}(B^0M^0)$, where $\rho$ is the Rayleigh quotient of the constant function. For the plotted values, these bounds give $\kappasp-1$ to a relative accuracy of $2\cdot10^{-5}$.}
    \label{fig:rates-2d}
\end{figure}

\begin{figure}[htbp]
\centering
\includegraphics[width=.94\linewidth]{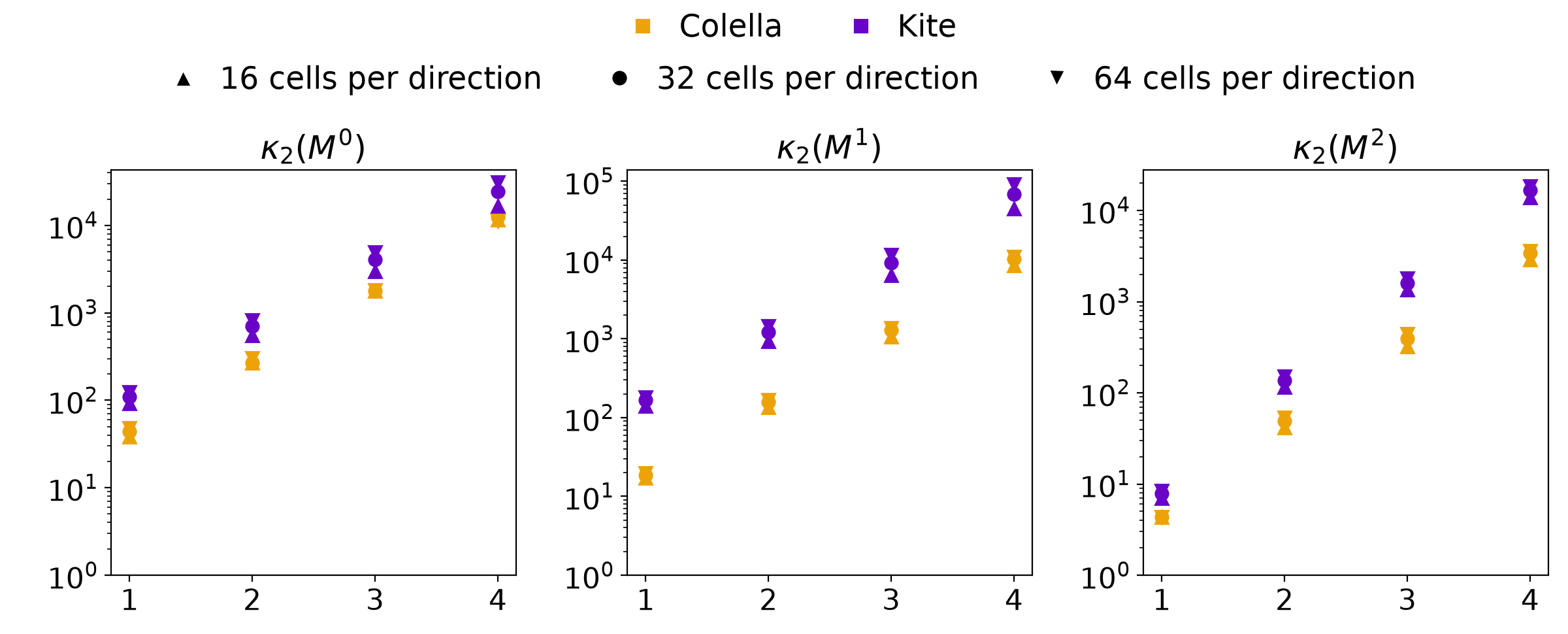}\\[.3em]
\includegraphics[width=.94\linewidth]{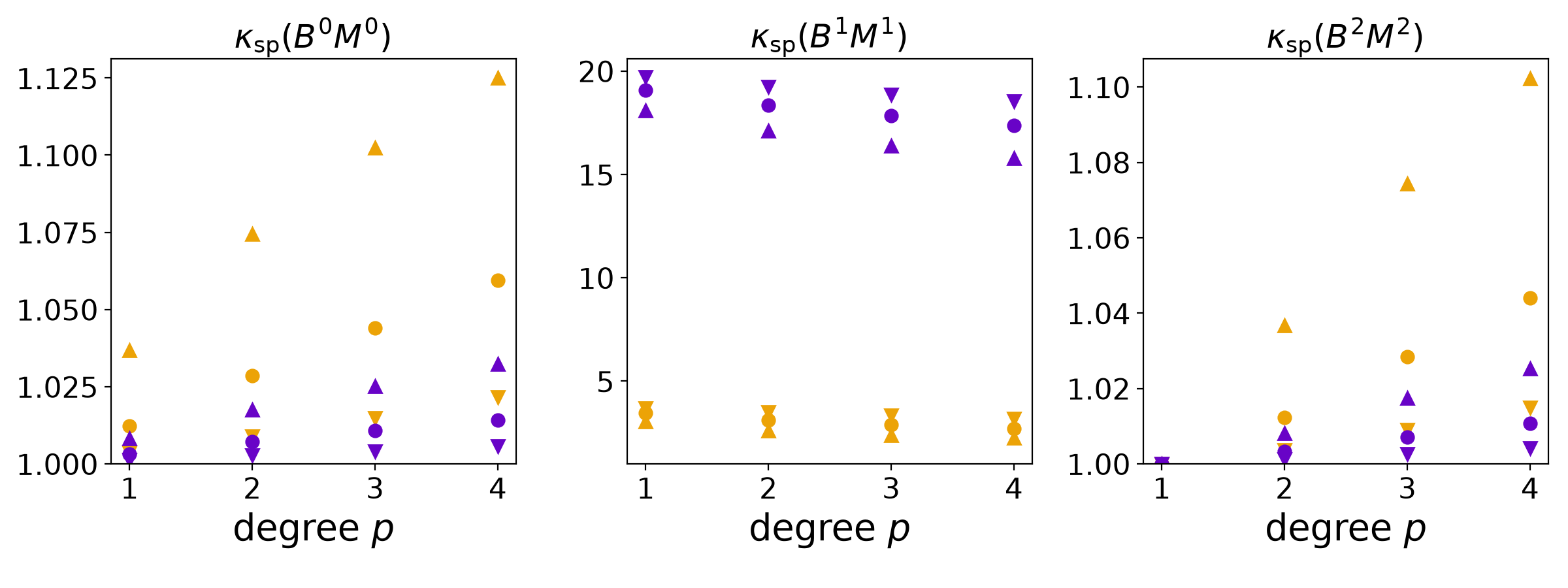}
\caption{Two-dimensional condition numbers versus the degree $p$ of $V_h^0$. Top: unpreconditioned mass matrices. Bottom: with the WHAM preconditioner $B^k$.}
\label{fig:cns-2d}
\end{figure}

The two-dimensional tests use $16$, $32$ and $64$ cells in each direction and degrees $p=1,2,3,4$. Figure~\ref{fig:cns-2d} shows the results. Without preconditioning, the condition numbers grow rapidly with the degree. With the WHAM preconditioner, the condition numbers for the scalar spaces $V_h^0$ and $V_h^2$ decrease towards one under mesh refinement. On the Colella domain with $p=4$, for instance, $\kappasp(B^0M^0)$ decreases from $1.13$ to $1.06$ and $1.02$. On finer meshes, up to $512$ cells per direction, the observed convergence rate of $\kappasp(B^0M^0)-1$ increases towards two on both domains, more slowly on the Kite domain (Figure~\ref{fig:rates-2d}), consistent with the exact-integral estimate in Corollary~\ref{cor:spline-convergence}.
For fixed mesh size, the scalar-space condition numbers in Figure~\ref{fig:cns-2d} increase mildly with the degree, in line with the degree dependence of the constant in Proposition~\ref{prop:spline-multiplier}. The preconditioned condition numbers for $V_h^2$ at degree $p$ coincide with those for $V_h^0$ at degree $p-1$: both use the same logical spline space, and their weights are reciprocal, $G_2=J^{-1}=G_0^{-1}$. Since $B_GM_G=(\widehat M^{-1}M_{G^{-1}})(\widehat M^{-1}M_G)$ and $B_{G^{-1}}M_{G^{-1}}=(\widehat M^{-1}M_G)(\widehat M^{-1}M_{G^{-1}})$ are products of the same two matrices in reverse order, they have the same eigenvalues. On the Kite domain, $J=1+4x_1+4x_2$ is linear, so $G_0\widehat v_h=J\widehat v_h\in\widehat V_h^0$ for every polynomial $\widehat v_h$ of degree $p-1$, and by the discussion following Lemma~\ref{lem:lower-bound} the smallest eigenvalue of $B^0M^0$ is exactly one. For $V_h^1$, condition numbers range from $2.2$ to $3.7$ on Colella and from $15.8$ to $19.7$ on Kite, increasing slightly under refinement. For the Kite weight $G_1$, $g_{\min}=1/9$ and $g_{\max}=9$, so Theorem~\ref{thm:general-spectral-window} gives $\kappasp(B^1M^1)\le1681/81\approx20.8$, close to the observed maximum. Corollary~\ref{cor:spline-convergence} does not apply because the two components of $\widehat V_h^1$ use different spline spaces.

\begin{figure}[htbp]
\centering
\includegraphics[width=.94\linewidth]{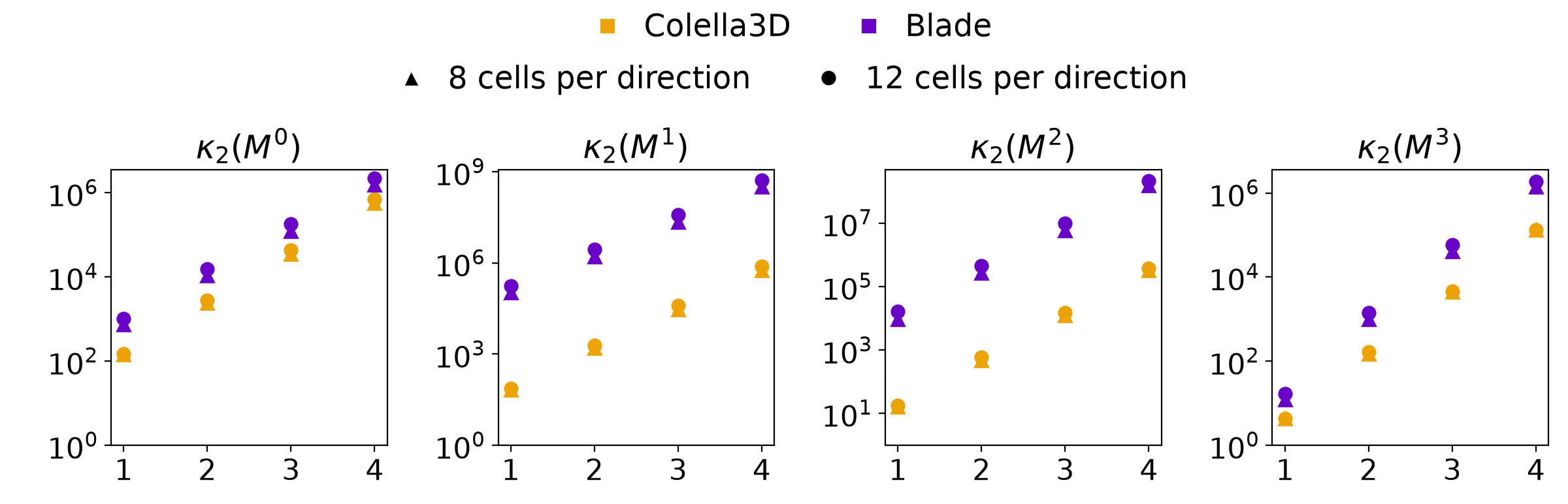}\\[.3em]
\includegraphics[width=.94\linewidth]{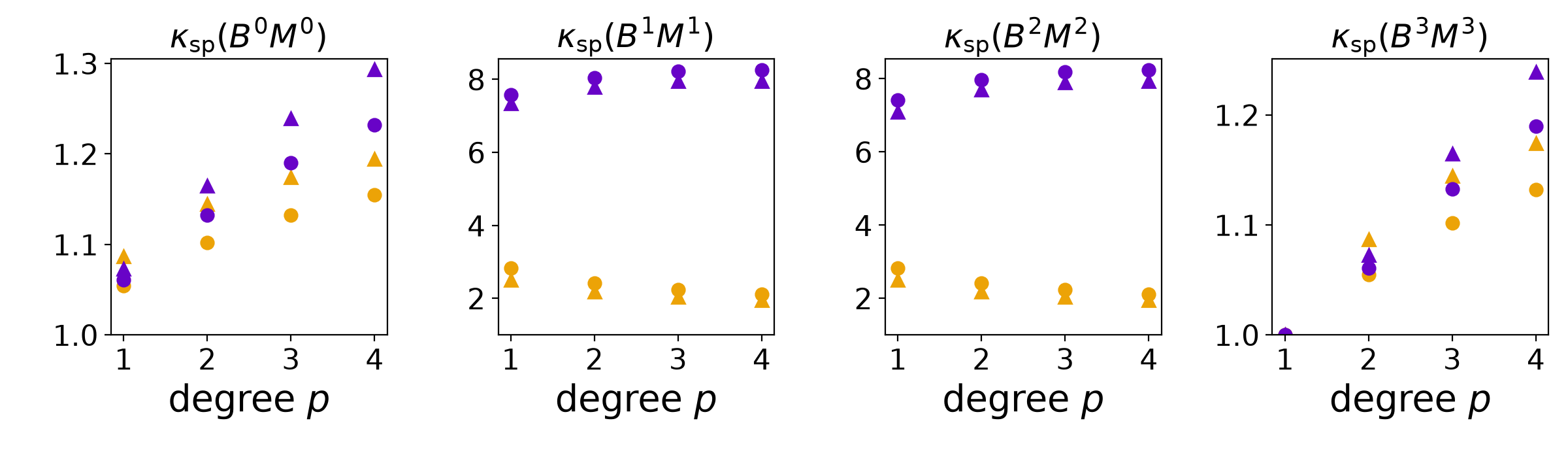}
\caption{Three-dimensional condition numbers versus the degree $p$ of $V_h^0$. Top: unpreconditioned mass matrices. Bottom: with the WHAM preconditioner $B^k$.}
\label{fig:cns-3d}
\end{figure}

In three dimensions, computing condition numbers is considerably more expensive, so we only use $8$ and $12$ cells in each direction, again with $p=1,2,3,4$ (Figure~\ref{fig:cns-3d}). From $8$ to $12$ cells, the condition numbers for the scalar spaces $V_h^0$ and $V_h^3$ decrease on both domains. Those for the vector-valued spaces $V_h^1$ and $V_h^2$ lie between $1.9$ and $2.9$ on the Colella domain and between $7.1$ and $8.3$ on the Blade domain, and increase slightly. As in two dimensions, $V_h^3$ at degree $p$ and $V_h^0$ at degree $p-1$ give identical preconditioned condition numbers, and $V_h^1$ and $V_h^2$ give nearly identical ones, since $G_2=G_1^{-1}$ but their logical spaces differ. Two mesh sizes are not enough to observe convergence rates, but these results are consistent with the two-dimensional ones. For all spaces, the condition numbers are much smaller than without preconditioning.

\subsection{Comparison with alternative mass preconditioners} \label{sec:5.2}
We now compare the condition numbers of $B^k$ with those of three other preconditioners. Let $\widehat M$ be the reference mass matrix of $\widehat V_h^k$, $D^k=\operatorname{diag}(M^k)$ and $\widehat D=\operatorname{diag}(\widehat M)$. We consider the Jacobi, Kronecker and LST preconditioners
\begin{equation}
B^k_{\mathrm J}=(D^k)^{-1},\quad B^k_{\mathrm K}=\widehat M^{-1},\quad
B^k_{\mathrm{LST}}=(D^k)^{-1/2}\widehat D^{1/2}\widehat M^{-1}\widehat D^{1/2}(D^k)^{-1/2}.
\end{equation}
The Jacobi and Kronecker preconditioners are standard choices: the former uses only the diagonal of $M^k$, while the latter ignores the geometry and the material tensor. The LST preconditioner \cite{loli2022easy} combines both by scaling the Kronecker preconditioner with the diagonals of $M^k$ and $\widehat M$. To the best of our knowledge, it is one of the most effective preconditioners for spline mass matrices. We use two two-dimensional regimes. The first, with $16$ cells per direction and $p=6$, is representative of $p$-refinement with high regularity, where the conditioning of spline mass matrices can deteriorate rapidly with the degree. The second, with $64$ cells and $p=3$, is representative of $h$-refinement to resolve smaller spatial scales. The three-dimensional comparison uses $8$ cells and $p=4$. The results are shown in Tables~\ref{tab:cns-comp-2d-p6}--\ref{tab:cns-comp-3d}.

\begin{table}[tbp]
\centering\scriptsize
\setlength{\tabcolsep}{4pt}
\begin{tabular}{lrrrrrr}
\toprule
& \multicolumn{2}{c}{$M^0$} & \multicolumn{2}{c}{$M^1$} & \multicolumn{2}{c}{$M^2$}\\
Method & Colella & Kite & Colella & Kite & Colella & Kite\\
\midrule
WHAM   & 1.16 & 1.05 & 2.07 & 14.8 & 1.14 & 1.04\\
LST    & 3.70 & 1.16 & 14.6 & 80.3 & 2.32 & 1.13\\
Kron.  & 4.28 & 8.76 & 13.9 & 80.3 & 4.28 & 8.71\\
Jacobi & $1.57\times10^{5}$ & $1.52\times10^{5}$ & $9.99\times10^{4}$ & $1.60\times10^{5}$ & $2.09\times10^{4}$ & $2.03\times10^{4}$\\
\bottomrule
\end{tabular}
\caption{Two-dimensional condition numbers $\kappasp(BM^k)$ for each preconditioner $B$, $16$ cells per direction and degree $p=6$.}
\label{tab:cns-comp-2d-p6}
\end{table}

\begin{table}[tbp]
\centering\scriptsize
\setlength{\tabcolsep}{4pt}
\begin{tabular}{lrrrrrr}
\toprule
& \multicolumn{2}{c}{$M^0$} & \multicolumn{2}{c}{$M^1$} & \multicolumn{2}{c}{$M^2$}\\
Method & Colella & Kite & Colella & Kite & Colella & Kite\\
\midrule
WHAM   & 1.01 & 1.00 & 3.33 & 18.9 & 1.01 & 1.00\\
LST    & 1.06 & 1.03 & 13.2 & 80.2 & 1.03 & 1.02\\
Kron.  & 4.37 & 8.87 & 14.8 & 80.3 & 4.37 & 8.82\\
Jacobi & 386 & 381 & 275 & 695 & 58.0 & 58.2\\
\bottomrule
\end{tabular}
\caption{Two-dimensional condition numbers $\kappasp(BM^k)$ for each preconditioner $B$, $64$ cells per direction and degree $p=3$.}
\label{tab:cns-comp-2d-p3}
\end{table}

\begin{table}[htbp]
\centering\footnotesize
\setlength{\tabcolsep}{4pt}
\begin{tabular}{lrrrr}
\toprule
& \multicolumn{2}{c}{$M^0$} & \multicolumn{2}{c}{$M^1$}\\
Method & C3D & Blade & C3D & Blade\\
\midrule
WHAM   & 1.19 & 1.29 & 1.94 & 7.96\\
LST    & 4.22 & 1.30 & 14.0 & 27.2\\
Kron.  & 4.09 & 32.6 & 11.9 & $6.50\times10^{4}$\\
Jacobi & $2.09\times10^{5}$ & $2.22\times10^{5}$ & $1.19\times10^{5}$ & $1.43\times10^{5}$\\
\midrule
& \multicolumn{2}{c}{$M^2$} & \multicolumn{2}{c}{$M^3$}\\
Method & C3D & Blade & C3D & Blade\\
\midrule
WHAM   & 1.94 & 7.93 & 1.17 & 1.24\\
LST    & 11.9 & 25.9 & 2.27 & 1.26\\
Kron.  & 11.9 & $5.45\times10^{4}$ & 4.08 & 31.7\\
Jacobi & $4.29\times10^{4}$ & $5.11\times10^{4}$ & $9.61\times10^{3}$ & $8.94\times10^{3}$\\
\bottomrule
\end{tabular}
\caption{Three-dimensional condition numbers $\kappasp(BM^k)$ for each preconditioner $B$, $8$ cells per direction and degree $p=4$. ``C3D'' denotes the extruded Colella domain.}
\label{tab:cns-comp-3d}
\end{table}

Across Tables~\ref{tab:cns-comp-2d-p6}--\ref{tab:cns-comp-3d}, $B^k$ gives the smallest condition number in every case. For scalar spaces, its advantage over LST can be small, consistent with the convergence of the LST condition number to one under mesh refinement for scalar spaces \cite{loli2022easy}. For vector-valued spaces, $B^k$ reduces the condition number by a factor of three to seven compared with the best of the other preconditioners.

The Kronecker preconditioner is particularly sensitive to the strongly distorted Blade domain. The diagonal scaling in LST removes most of this deterioration, and $B^k$ reduces the condition numbers further. On the Kite domain, by contrast, the scaling does not improve the condition number for $M^1$, while $B^k$ does.

\subsection{Preconditioned conjugate-gradient iterations and wall-clock time} \label{sec:pcg}
We now compare PCG iteration counts and solve times to assess how conditioning and preconditioner application cost affect solver performance. We solve the mass systems of $L^2$ projections of the scalar functions $f_2(x,y)=\cos(\pi x)\cos(\pi y)$ in two and $f_3(x,y,z)=\cos(\pi x)\cos(\pi y)\cos(\pi z)$ in three dimensions, and of the vector-valued functions $(f_2,f_2)^T$ and $(f_3,f_3,f_3)^T$. Here, $x$, $y$ and $z$ denote the physical coordinates. In two dimensions, we use the two discretizations of Section~\ref{sec:5.2} ($16$ cells with $p=6$, and $64$ cells with $p=3$); in three dimensions, we use $16$ cells with $p=5$ and $32$ cells with $p=3$. Tables~\ref{tab:pcg-2d-p6}--\ref{tab:pcg-3d-p3} report iteration counts and solve times, excluding setup. WHAM is most advantageous when repeated solves with the same mass matrix amortize its higher setup cost. The 2D setup ranges were $1.06$--$3.32$~s (WHAM), $0.019$--$0.051$~s (LST), and $0.042$--$0.056$~s (Kronecker). The 3D ranges were $1.88$--$22.7$, $0.041$--$0.283$, and $0.071$--$0.087$~s, respectively.
Within each system, all PCG solves start from zero and stop when the Euclidean residual norm falls below the same absolute tolerance, $10^{-8}$, or after $1000$ iterations. Solve times are averaged over $100$ solves with WHAM, LST and Kronecker, and over $3$ solves for the considerably slower solves with Jacobi, without preconditioner, and with Kronecker on the Blade domain.

\begin{table}[htbp]
\centering\scriptsize
\setlength{\tabcolsep}{2.5pt}
\begin{tabular}{lrrrr}
\toprule
& \multicolumn{2}{c}{$M^0$} & \multicolumn{2}{c}{$M^1$}\\
Method & Colella & Kite & Colella & Kite\\
\midrule
WHAM   & 1 / $2.43\!\times\!10^{-4}$ & 1 / $2.54\!\times\!10^{-4}$ & 2 / $1.12\!\times\!10^{-3}$ & 18 / $6.83\!\times\!10^{-3}$\\
LST    & 7 / $6.80\!\times\!10^{-4}$ & 4 / $4.51\!\times\!10^{-4}$ & 30 / $7.98\!\times\!10^{-3}$ & 77 / $2.06\!\times\!10^{-2}$\\
Kron.  & 12 / $8.08\!\times\!10^{-4}$ & 20 / $1.34\!\times\!10^{-3}$ & 31 / $5.88\!\times\!10^{-3}$ & 75 / $1.46\!\times\!10^{-2}$\\
Jacobi & 64 / $2.44\!\times\!10^{-3}$ & 372 / $1.42\!\times\!10^{-2}$ & 256 / $3.27\!\times\!10^{-2}$ & $>1000$ / $>1.32\!\times\!10^{-1}$\\
None   & 163 / $5.82\!\times\!10^{-3}$ & 383 / $1.25\!\times\!10^{-2}$ & 565 / $6.05\!\times\!10^{-2}$ & $>1000$ / $>1.06\!\times\!10^{-1}$\\
\midrule
& \multicolumn{2}{c}{$M^2$}\\
Method & Colella & Kite\\
\midrule
WHAM   & 2 / $3.03\!\times\!10^{-4}$ & 2 / $3.21\!\times\!10^{-4}$\\
LST    & 10 / $8.32\!\times\!10^{-4}$ & 5 / $4.84\!\times\!10^{-4}$\\
Kron.  & 20 / $1.10\!\times\!10^{-3}$ & 27 / $1.53\!\times\!10^{-3}$\\
Jacobi & 311 / $9.22\!\times\!10^{-3}$ & 520 / $1.54\!\times\!10^{-2}$\\
None   & 707 / $1.64\!\times\!10^{-2}$ & $>1000$ / $>2.37\!\times\!10^{-2}$\\
\bottomrule
\end{tabular}
\caption{Two-dimensional PCG solves, $16$ cells per direction and degree $p=6$. Each entry gives the number of iterations and the solve time in seconds.}
\label{tab:pcg-2d-p6}
\end{table}

\begin{table}[htbp]
\centering\scriptsize
\setlength{\tabcolsep}{3.5pt}
\begin{tabular}{lrrrr}
\toprule
& \multicolumn{2}{c}{$M^0$} & \multicolumn{2}{c}{$M^1$}\\
Method & Colella & Kite & Colella & Kite\\
\midrule
WHAM   & 1 / $7.95\!\times\!10^{-4}$ & 1 / $7.83\!\times\!10^{-4}$ & 3 / $4.38\!\times\!10^{-3}$ & 18 / $2.01\!\times\!10^{-2}$\\
LST    & 3 / $9.93\!\times\!10^{-4}$ & 2 / $7.64\!\times\!10^{-4}$ & 30 / $2.10\!\times\!10^{-2}$ & 81 / $5.45\!\times\!10^{-2}$\\
Kron.  & 13 / $2.92\!\times\!10^{-3}$ & 20 / $4.46\!\times\!10^{-3}$ & 33 / $1.91\!\times\!10^{-2}$ & 80 / $4.41\!\times\!10^{-2}$\\
Jacobi & 20 / $2.11\!\times\!10^{-3}$ & 29 / $3.06\!\times\!10^{-3}$ & 73 / $2.51\!\times\!10^{-2}$ & 174 / $6.32\!\times\!10^{-2}$\\
None   & 92 / $8.49\!\times\!10^{-3}$ & 182 / $1.69\!\times\!10^{-2}$ & 155 / $4.68\!\times\!10^{-2}$ & 527 / $1.58\!\times\!10^{-1}$\\
\midrule
& \multicolumn{2}{c}{$M^2$}\\
Method & Colella & Kite\\
\midrule
WHAM   & 2 / $8.77\!\times\!10^{-4}$ & 2 / $8.73\!\times\!10^{-4}$\\
LST    & 4 / $1.02\!\times\!10^{-3}$ & 4 / $1.01\!\times\!10^{-3}$\\
Kron.  & 21 / $3.59\!\times\!10^{-3}$ & 30 / $5.06\!\times\!10^{-3}$\\
Jacobi & 53 / $3.25\!\times\!10^{-3}$ & 52 / $3.31\!\times\!10^{-3}$\\
None   & 118 / $6.12\!\times\!10^{-3}$ & 152 / $7.77\!\times\!10^{-3}$\\
\bottomrule
\end{tabular}
\caption{Two-dimensional PCG solves, $64$ cells per direction and degree $p=3$. Each entry gives the number of iterations and the solve time in seconds.}
\label{tab:pcg-2d-p3}
\end{table}

\begin{table}[htbp]
\centering\scriptsize
\setlength{\tabcolsep}{3.5pt}
\begin{tabular}{lrrrr}
\toprule
& \multicolumn{2}{c}{$M^0$} & \multicolumn{2}{c}{$M^1$}\\
Method & C3D & Blade & C3D & Blade\\
\midrule
WHAM   & 1 / $1.60\!\times\!10^{-2}$ & 1 / $1.60\!\times\!10^{-2}$ & 2 / $1.09\!\times\!10^{-1}$ & 3 / $2.58\!\times\!10^{-1}$\\
LST    & 5 / $2.62\!\times\!10^{-2}$ & 3 / $1.71\!\times\!10^{-2}$ & 26 / $5.17\!\times\!10^{-1}$ & 39 / $1.36$\\
Kron.  & 10 / $4.48\!\times\!10^{-2}$ & 27 / $1.16\!\times\!10^{-1}$ & 28 / $5.42\!\times\!10^{-1}$ & $>1000$ / $>33.1$\\
Jacobi & 41 / $1.57\!\times\!10^{-1}$ & 35 / $1.33\!\times\!10^{-1}$ & 181 / $3.25$ & 270 / $8.72$\\
None   & 213 / $7.98\!\times\!10^{-1}$ & 228 / $8.47\!\times\!10^{-1}$ & 837 / $14.8$ & $>1000$ / $>31.9$\\
\midrule
& \multicolumn{2}{c}{$M^2$} & \multicolumn{2}{c}{$M^3$}\\
Method & C3D & Blade & C3D & Blade\\
\midrule
WHAM   & 4 / $1.94\!\times\!10^{-1}$ & 7 / $4.83\!\times\!10^{-1}$ & 3 / $2.51\!\times\!10^{-2}$ & 3 / $2.53\!\times\!10^{-2}$\\
LST    & 31 / $6.42\!\times\!10^{-1}$ & 45 / $1.42$ & 9 / $3.34\!\times\!10^{-2}$ & 6 / $2.39\!\times\!10^{-2}$\\
Kron.  & 33 / $6.60\!\times\!10^{-1}$ & $>1000$ / $>30.3$ & 21 / $7.17\!\times\!10^{-2}$ & 62 / $2.06\!\times\!10^{-1}$\\
Jacobi & 399 / $7.37$ & 488 / $14.3$ & 405 / $1.20$ & 393 / $1.16$\\
None   & $>1000$ / $>18.3$ & $>1000$ / $>29.1$ & $>1000$ / $>2.89$ & $>1000$ / $>2.89$\\
\bottomrule
\end{tabular}
\caption{Three-dimensional PCG solves, $16$ cells per direction and degree $p=5$. Each entry gives the number of iterations and the solve time in seconds; C3D as in Table~\ref{tab:cns-comp-3d}.}
\label{tab:pcg-3d-p5}
\end{table}

\begin{table}[htbp]
\centering\scriptsize
\setlength{\tabcolsep}{3.5pt}
\begin{tabular}{lrrrr}
\toprule
& \multicolumn{2}{c}{$M^0$} & \multicolumn{2}{c}{$M^1$}\\
Method & C3D & Blade & C3D & Blade\\
\midrule
WHAM   & 1 / $3.14\!\times\!10^{-2}$ & 1 / $3.13\!\times\!10^{-2}$ & 3 / $2.49\!\times\!10^{-1}$ & 6 / $7.87\!\times\!10^{-1}$\\
LST    & 3 / $3.50\!\times\!10^{-2}$ & 2 / $2.57\!\times\!10^{-2}$ & 26 / $8.93\!\times\!10^{-1}$ & 40 / $2.40$\\
Kron.  & 11 / $9.72\!\times\!10^{-2}$ & 26 / $2.28\!\times\!10^{-1}$ & 28 / $9.19\!\times\!10^{-1}$ & $>1000$ / $>57.1$\\
Jacobi & 17 / $1.22\!\times\!10^{-1}$ & 15 / $1.10\!\times\!10^{-1}$ & 81 / $2.25$ & 130 / $6.94$\\
None   & 102 / $6.94\!\times\!10^{-1}$ & 125 / $8.61\!\times\!10^{-1}$ & 323 / $8.71$ & $>1000$ / $>52.6$\\
\midrule
& \multicolumn{2}{c}{$M^2$} & \multicolumn{2}{c}{$M^3$}\\
Method & C3D & Blade & C3D & Blade\\
\midrule
WHAM   & 5 / $2.73\!\times\!10^{-1}$ & 11 / $9.82\!\times\!10^{-1}$ & 3 / $2.80\!\times\!10^{-2}$ & 3 / $2.79\!\times\!10^{-2}$\\
LST    & 32 / $8.32\!\times\!10^{-1}$ & 46 / $2.03$ & 5 / $2.40\!\times\!10^{-2}$ & 6 / $2.77\!\times\!10^{-2}$\\
Kron.  & 35 / $8.48\!\times\!10^{-1}$ & $>1000$ / $>41.9$ & 22 / $8.53\!\times\!10^{-2}$ & 64 / $2.63\!\times\!10^{-1}$\\
Jacobi & 133 / $2.62$ & 186 / $7.08$ & 110 / $2.77\!\times\!10^{-1}$ & 103 / $2.63\!\times\!10^{-1}$\\
None   & 419 / $8.10$ & $>1000$ / $>37.3$ & 324 / $7.79\!\times\!10^{-1}$ & 690 / $1.66$\\
\bottomrule
\end{tabular}
\caption{Three-dimensional PCG solves, $32$ cells per direction and degree $p=3$. Each entry gives the number of iterations and the solve time in seconds; C3D as in Table~\ref{tab:cns-comp-3d}.}
\label{tab:pcg-3d-p3}
\end{table}

The WHAM preconditioner $B^k$ requires the fewest PCG iterations in every solve. For vector-valued spaces, it also gives the shortest solve times, by a factor of $2.1$--$5.3$ compared with the fastest alternative. For scalar spaces, $B^k$ and LST both converge within a few iterations ($1$--$3$ and $2$--$10$), and their solve times are comparable: $B^k$ is up to $2.8$ times faster, but in five of the $16$ cases LST is faster by up to about $20\%$, a difference that also occurs between repeated runs.

Each iteration with $B^k$ typically costs twice as much as with LST in two dimensions and two to three times as much in three dimensions. For vector-valued spaces, the reduction in iterations more than compensates for this cost. Timings depend on the problem size, implementation, and hardware. Matrix-free, sum-factorized, and parallel implementations could further reduce the cost of the weighted mass product \cite{BressanTakacs2019,sangalli2018matrix}.

The numbers of iterations with $B^k$ are also considerably smaller than the condition numbers suggest. Starting from the zero vector, the initial error is the solution $\mathbf x$ itself, and PCG stops once the residual satisfies $\|\mathbf r_k\|_2<10^{-8}$. Since $\|\mathbf r_k\|_2=\|M^k\mathbf e_k\|_2\le\lambda_{\max}(M^k)^{1/2}\|\mathbf e_k\|_{M^k}$, the estimate \eqref{eq:intro-cg} guarantees this after at most
\[
    \biggl\lceil\ln\frac{2C}{10^{-8}}\bigg/\ln\frac{\sqrt{\kappasp}+1}{\sqrt{\kappasp}-1}\biggr\rceil,
    \qquad C=\lambda_{\max}(M^k)^{1/2}\,\|\mathbf x\|_{M^k},
\]
iterations. For $M^1$ with $16$ cells and $p=6$, this bound gives $40$ iterations for $B^1$ and $95$ for the LST preconditioner on the Kite domain ($C=7.6$, $\kappasp=14.8$ and $80.3$, Table~\ref{tab:cns-comp-2d-p6}), and $12$ and $37$ on the Colella domain ($C=2.0$). The actual numbers are $18$ and $77$ on the Kite domain, and $2$ and $30$ on the Colella domain.

\begin{figure}[htbp]
\centering
\includegraphics[width=\linewidth]{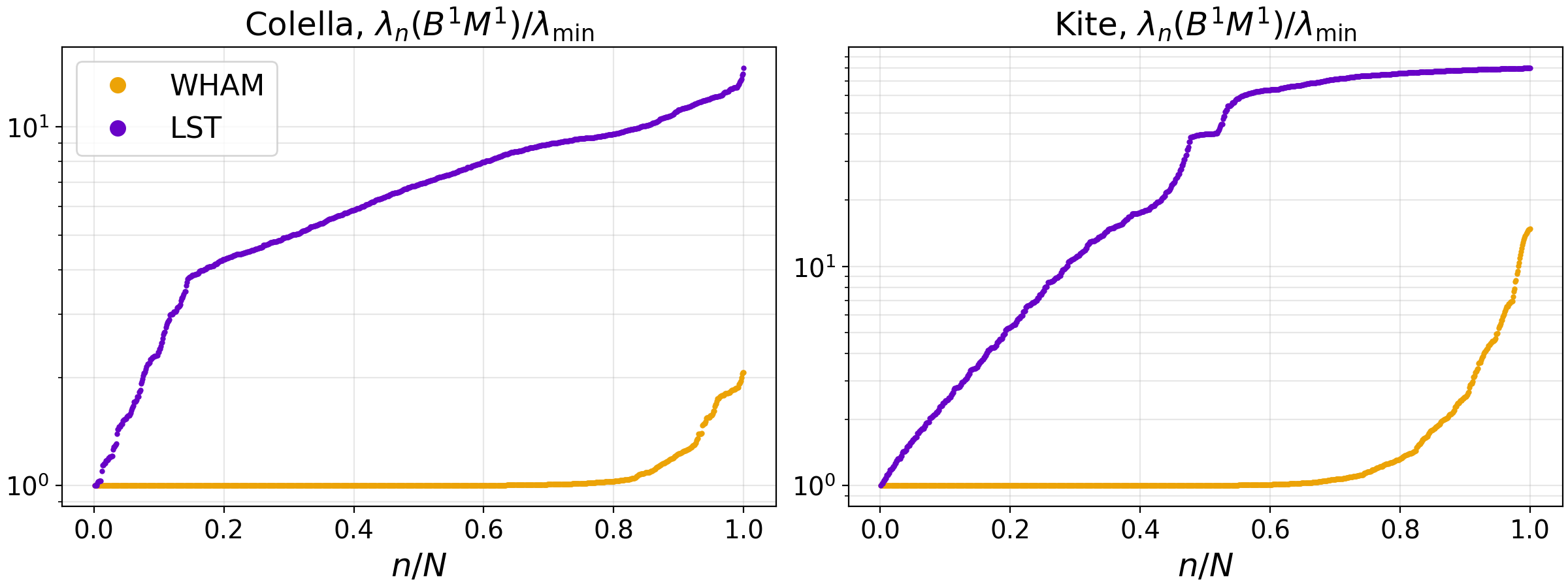}
\caption{Sorted eigenvalues $\lambda_n$ of $B^1M^1$, divided by the smallest one, for the WHAM and the LST preconditioner on the Colella and Kite domains with $16$ cells and $p=6$, where $N$ is the number of eigenvalues.}
\label{fig:eigenvalues}
\end{figure}

The bound uses only the extreme eigenvalues. Figure~\ref{fig:eigenvalues} shows all eigenvalues of $B^1M^1$ for both domains, sorted and divided by the smallest one. With $B^1$, $73\%$ (Colella) and $60\%$ (Kite) of them lie within $1\%$ of $\lambda_{\min}$, and only the remaining ones increase towards $\lambda_{\max}$. With the LST preconditioner, the eigenvalues increase over the whole range: the central $90\%$ of them span a factor of $7.8$ (Colella) and $49$ (Kite), compared with $1.6$ and $5.0$ with $B^1$. Moreover, the initial error lies almost entirely in the span of the eigenvectors of $B^1M^1$ whose eigenvalues are close to $\lambda_{\min}$: only a fraction $10^{-10}$ (Colella) and $3\cdot10^{-5}$ (Kite) of $\|\mathbf x\|_{M^1}^2$ belongs to eigenvalues above $1.01\lambda_{\min}$, consistent with Remark~\ref{rem:rough-eigenvectors}. With the LST preconditioner, the initial error is spread over a large part of the spectrum. If each eigenvalue is weighted by the share of $\|\mathbf x\|_{M^1}^2$ on its eigenvector, the $5\%$ and $95\%$ quantiles of the weighted eigenvalues differ by a factor of $3.2$ (Colella) and $13$ (Kite) with the LST preconditioner, and by less than $0.01\%$ with $B^1$. Our experiments use smooth right-hand sides; right-hand sides with more high-frequency content would require more iterations, but never more than the bound above, with $C$ computed for the respective right-hand side.

\subsection{Anisotropic Maxwell problem and repeated constrained solves} \label{sec:anisotropic_maxwell}
\begin{figure}[htbp]
\centering
\includegraphics[width=.31\linewidth]{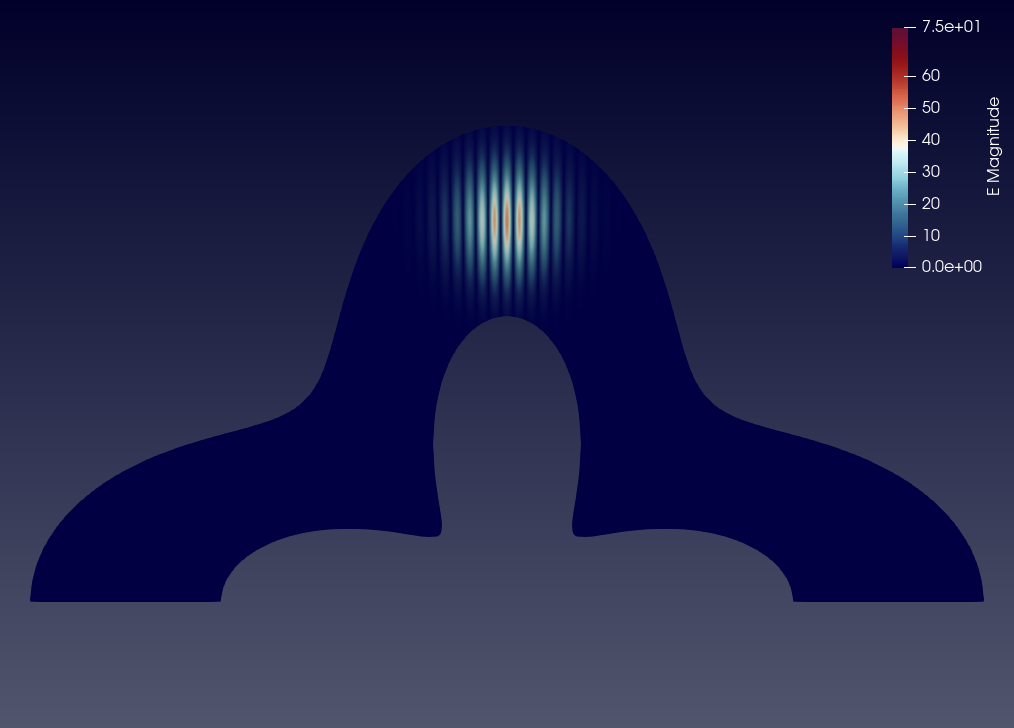}\hfill
\includegraphics[width=.31\linewidth]{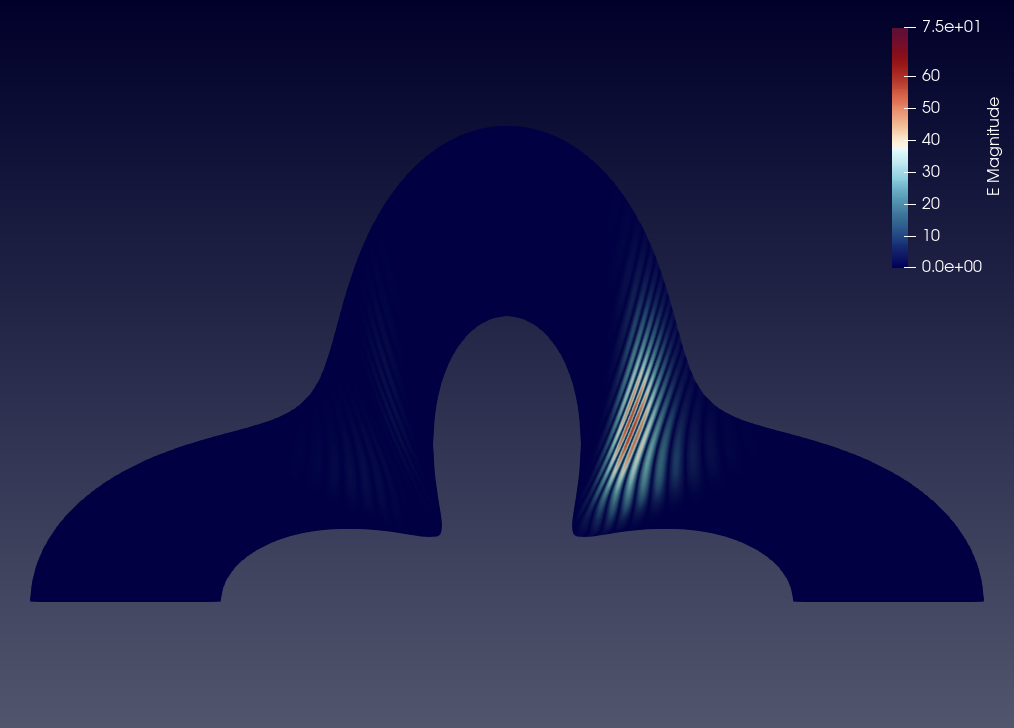}\hfill
\includegraphics[width=.31\linewidth]{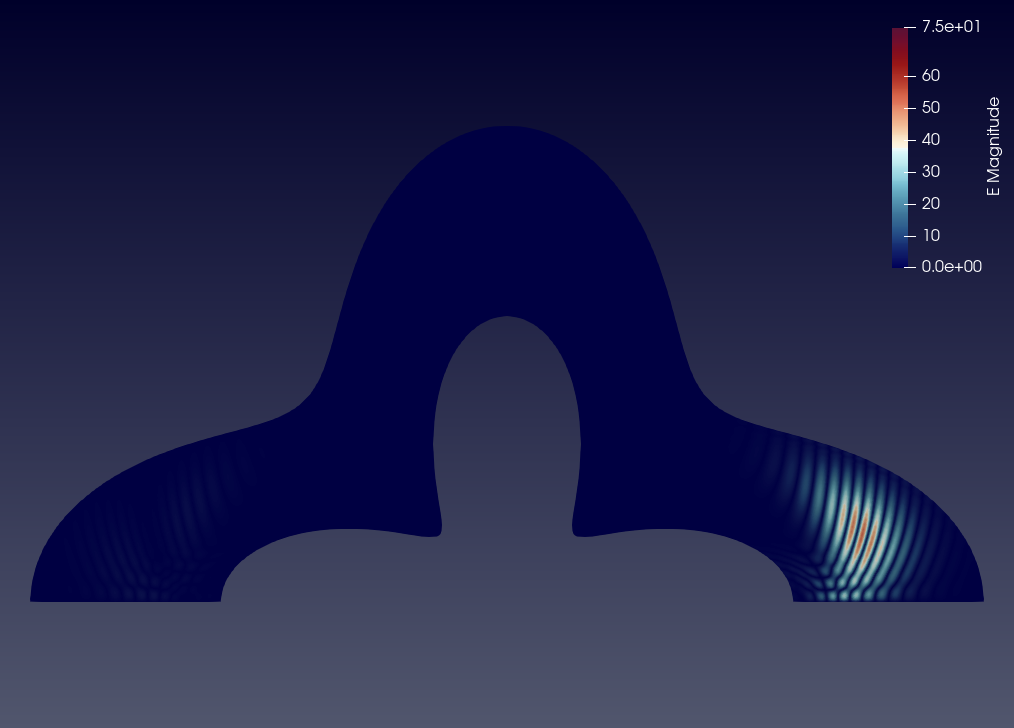}\\[.35em]
\includegraphics[width=.31\linewidth]{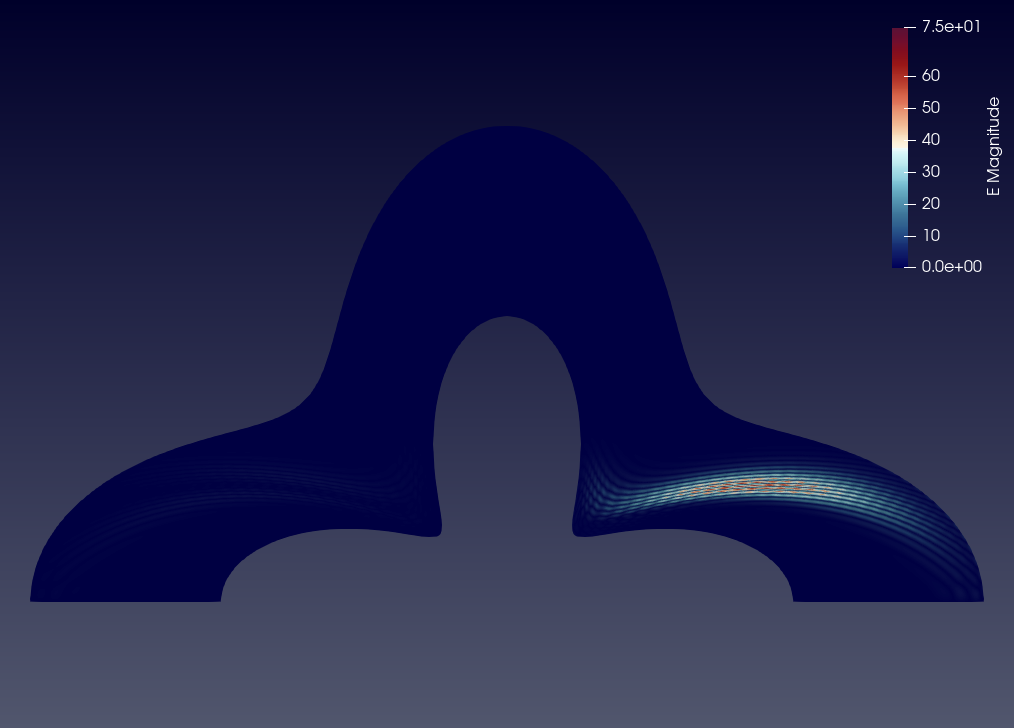}\hfill
\includegraphics[width=.31\linewidth]{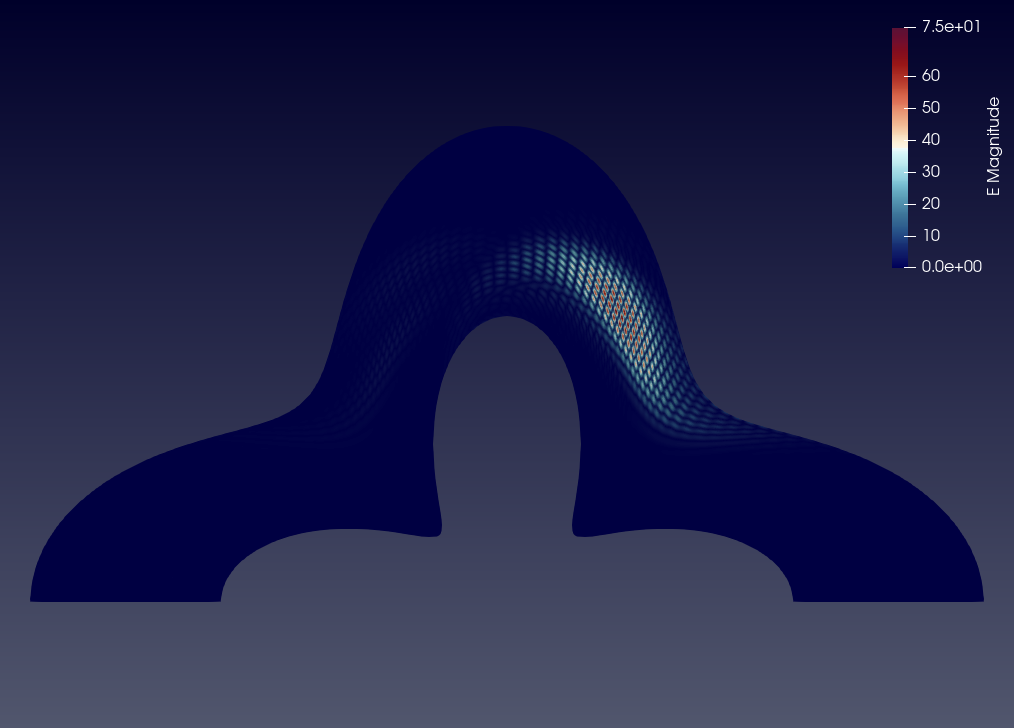}\hfill
\includegraphics[width=.31\linewidth]{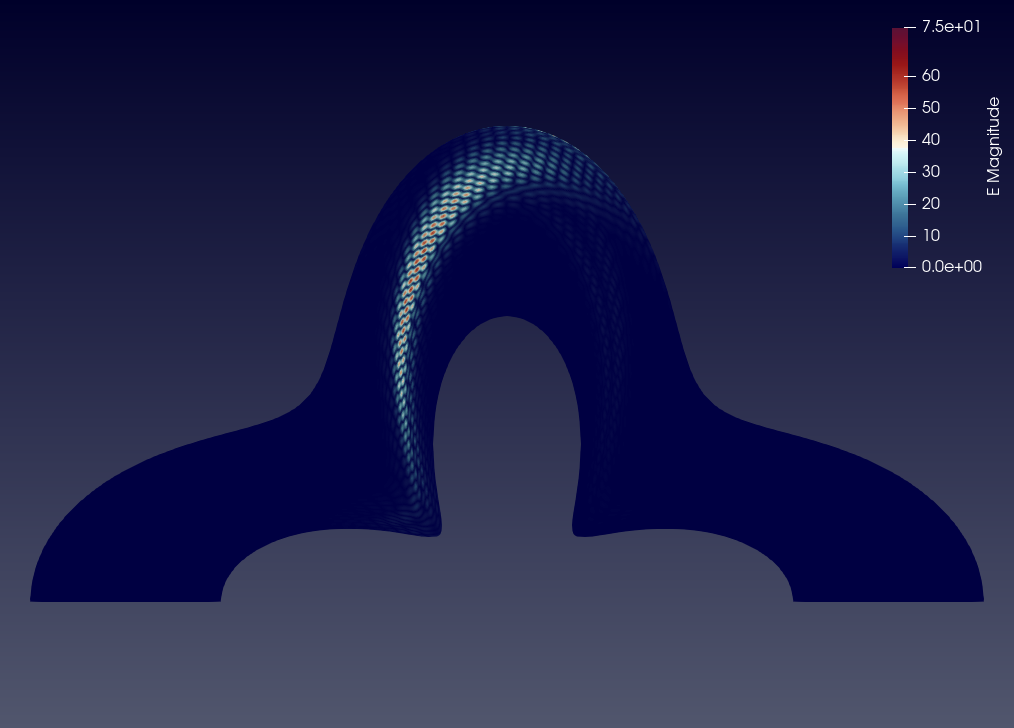}
\caption{Magnitude of the discrete electric field at $t=0,2,4,6,8,10$ from left to right and top to bottom. The packet propagates predominantly along the high-permittivity angular direction, is distorted by the rotating principal frame, and subsequently reflects from the boundary.}
\label{fig:maxwell-snapshots}
\end{figure}

In the last experiment, we solve the two-dimensional transverse-electric Maxwell system in a stationary anisotropic medium,
\[
\partial_t\mathbf D=\nabla^\perp H,\qquad
\partial_tB=-\nabla\times\mathbf E,\qquad
\mathbf D=\boldsymbol\epsilon\mathbf E,\qquad B=H,
\]
where $\nabla^\perp H=(\partial_yH,-\partial_xH)^T$ and $\nabla\times\mathbf E=\partial_xE_2-\partial_yE_1$ in the physical coordinates $(x,y)$, with $\nabla\cdot\mathbf D=0$ and the perfectly conducting boundary condition that the tangential component of $\mathbf E$ vanishes. The domain is the image of the unit square under
\begin{equation}
\label{eq:wiggly-annulus}
F_{\mathrm{CQ}}(x_1,x_2)=
\begin{pmatrix}
\bigl(R_0+(R_1-R_0)x_1+(R_0/2)\cos(4\pi x_2)\bigr)\cos(\pi x_2)\\
\bigl(R_0+(R_1-R_0)x_1+(R_0/2)\cos(4\pi x_2)\bigr)\sin(\pi x_2)
\end{pmatrix},
\end{equation}
with $R_0=2$ and $R_1=4$ (Figure~\ref{fig:maxwell-snapshots}). Let $\mathbf a_1$ be the normalized vector parallel to $\partial_{x_2}F_{\mathrm{CQ}}$ and $\mathbf a_2$ the normalized vector orthogonal to it. We set
\begin{equation}
\label{eq:epsilon-tensor}
\boldsymbol\epsilon=\epsilon_1\mathbf a_1\otimes\mathbf a_1+\epsilon_2\mathbf a_2\otimes\mathbf a_2,
\qquad \epsilon_1\gg\epsilon_2>0,
\end{equation}
so that the principal direction of the permittivity follows the curved channel. We use $\epsilon_1=100$ and $\epsilon_2=0.5$. In the notation of \eqref{eq:intro-G}, the material tensor of $V_h^1$ is $\Gamma_1=\boldsymbol\epsilon$. The resulting weight $G_1=J\,P_1^T(\boldsymbol\epsilon\circ F_{\mathrm{CQ}})P_1$ combines the geometry with a strongly anisotropic material tensor.

We use the sequence $V_h^0\xrightarrow{\nabla}V_h^1\xrightarrow{\nabla\times}V_h^2$ and the constrained space $V_{h,0}^1$ of Section~\ref{sec:bc}. The semi-discrete problem is: find $B_h(t)\in V_h^2$ and $\mathbf E_h(t)\in V_{h,0}^1$ such that, for all $C_h\in V_h^2$ and $\mathbf v_h\in V_{h,0}^1$,
\begin{equation}
\partial_t(B_h,C_h)=-(\nabla\times\mathbf E_h,C_h),\qquad
\partial_t(\mathbf E_h,\mathbf v_h)_{\boldsymbol\epsilon}=(B_h,\nabla\times\mathbf v_h),
\end{equation}
where $(\cdot,\cdot)$ is the $L^2(\Omega)$ inner product and $(\mathbf u,\mathbf v)_{\boldsymbol\epsilon}=\int_\Omega\boldsymbol\epsilon\mathbf u\cdot\mathbf v\,dx$. Let $M^1=M_{G_1}$ be the mass matrix of $V_h^1$ with $\Gamma_1=\boldsymbol\epsilon$, $M^2=M_{G_2}$ the mass matrix of $V_h^2$ with $\Gamma_2=1$, $\mathsf C$ the matrix of the curl, and $I_0$ and $M^1_0=I_0M^1I_0+(I-I_0)$ as in Section~\ref{sec:bc}. Writing $\mathbf e^n$ and $\mathbf b^n$ for the coefficient vectors of $\mathbf E_h$ and $B_h$ at time step $n$, the leapfrog scheme reads
\begin{align}
    \mathbf b^{n+1/2}&=\mathbf b^n-\frac{\Delta t}{2}\mathsf C\mathbf e^n,\label{eq:maxwell-leapfrog-1}\\
    M^1_0\mathbf e^{n+1}
    &=I_0\left(M^1\mathbf e^n+\Delta t\,\mathsf C^TM^2\mathbf b^{n+1/2}\right),\label{eq:maxwell-leapfrog-2}\\
    \mathbf b^{n+1}&=\mathbf b^{n+1/2}-\frac{\Delta t}{2}\mathsf C\mathbf e^{n+1}.\label{eq:maxwell-leapfrog-3}
\end{align}
Each time step thus contains one solve with $M^1_0$. The other two substeps do not depend on the preconditioner. We solve with PCG, starting from the zero vector, until the Euclidean norm of the residual falls below the absolute tolerance $10^{-10}$, with at most $10^4$ iterations. We compare WHAM ($B^1_0=B_{G_1,0}$), Jacobi, Kronecker, LST and unpreconditioned PCG with constrained variants from Section~\ref{sec:bc}; direct solves may be competitive here, but we omit them to focus on iterative preconditioning. We use $[n_{x_1},n_{x_2}]=[32,256]$ cells and $[p_{x_1},p_{x_2}]=[4,4]$, where the fine angular resolution captures the small-scale wave structure along the curved channel. The simulation uses $\Delta t=5\times10^{-4}$ and final time $T=10$, corresponding to $20000$ time steps.

The initial field is a wave packet centered at $\mathbf x_c=(0,4)$, in the middle of the channel, with width $\sigma=0.4$. We choose the wave vector $\mathbf k_0=7.5\pi(1,0)^T$, parallel to $\mathbf a_1(\mathbf x_c)$, set $\mathbf k_0^\perp=(0,-7.5\pi)^T$, define $g(\mathbf x)=\exp(-|\mathbf x-\mathbf x_c|^2/(2\sigma^2))$, $\varphi(\mathbf x)=\mathbf k_0\cdot(\mathbf x-\mathbf x_c)$ and $\psi=g\sin\varphi$, and set
\[
\mathbf D(0)=\nabla^\perp\psi,\quad
\mathbf E(0)=\boldsymbol\epsilon^{-1}\mathbf D(0),
\quad
B(0)=-\omega_0g\cos\varphi,
\quad
\omega_0^2=(\mathbf k_0^\perp)^T\boldsymbol\epsilon(\mathbf x_c)^{-1}\mathbf k_0^\perp.
\]
The discrete initial data are obtained with the commuting projections, after which the boundary coefficients of $\mathbf e^0$ are set to zero.

\begin{figure}[tbp]
\centering
\includegraphics[width=.90\linewidth]{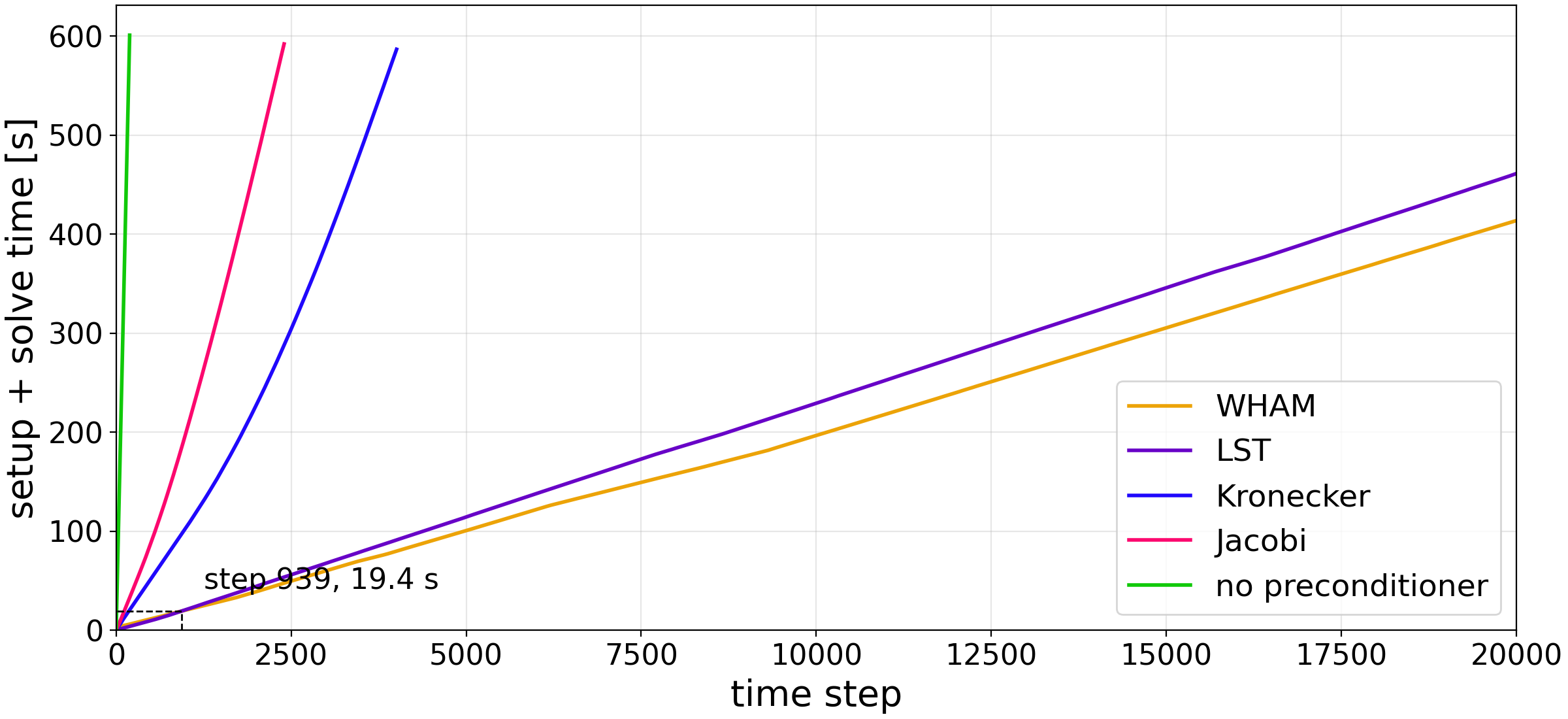}
\caption{Setup time plus accumulated solve time versus time step for the anisotropic Maxwell experiment. The dashed lines mark the time step after which $B^1_0$ has taken less total time than the LST preconditioner.}
\label{fig:maxwell-runtime}
\end{figure}

Figure~\ref{fig:maxwell-runtime} shows setup time plus accumulated solve time. Setup time was measured once, and solve time at every step of a single run. Runs were stopped if they reached the ten-minute limit. With $B^1_0$, PCG requires $3$--$5$ iterations per step, $4.7$ on average, compared with $8$--$10$, or $9.8$ on average, for LST. Kronecker, Jacobi, and no preconditioner require on average $77$, $172$, and $2277$ iterations over the completed steps and are approximately $7$, $12$, and $150$ times slower per solve than $B^1_0$, reaching $4006$, $2399$, and $193$ time steps within the limit, respectively.

$B^1_0$ setup takes $3.20$~s, compared with $0.0967$~s for LST. Mean solve times are $0.0205$~s and $0.0231$~s, respectively, although each $B^1_0$ iteration costs about $1.9$ times as much. These means predict break-even after about $1200$ steps; the measured run crosses at step $939$ ($19.4$~s). As iteration counts increase, the per-step saving falls from $3.3$~ms over the first $939$ steps to $1.5$~ms over the second half. Total setup and solve time over $20000$ steps is $414$~s with $B^1_0$ and $461$~s with LST.

\section{Conclusion}
\label{sec:conclusion}
We have analyzed weight-adjusted mass approximation as a preconditioner for scalar- and matrix-weighted mass matrices, with application to mapped spline de Rham spaces. We established mesh-independent spectral bounds and identified conditions under which the spectrum clusters near one; for mixed-component spaces such as the spline $H(\mathrm{curl})$ and $H(\mathrm{div})$ spaces, it remains bounded but need not converge to one. In numerical experiments, the preconditioner required the fewest PCG iterations among those tested and gave the greatest solve-time advantage for vector-valued spaces.
Future work includes faster weighted mass products through matrix-free and sum-factorized methods \cite{BressanTakacs2019,sangalli2018matrix} and parallel implementations, and extending the approach to multi-patch geometries and singular parametrizations. Another direction is to identify reciprocal weights for other mapped complexes, such as spline discretizations of the elasticity complex \cite{bonizzoni2025discrete}.

\appendix
\section{Tensor-product spline spaces}
\label{app:mappings}
Let $\Xi=(\xi_1,\ldots,\xi_{n+p+1})$ be an open knot vector on $[0,1]$ for degree $p\ge1$, and let $S_p(\Xi)=\operatorname{span}\{B_{i,p}\}_{i=1}^n$, where $B_{i,p}$ are the B-splines of the Cox--de Boor recursion \cite{cox1972numerical,deboor1972calculating}. Removing the first and last knots gives $\Xi'=(\xi_2,\ldots,\xi_{n+p})$ and $D_p(\Xi):=S_{p-1}(\Xi')$, with $\frac{d}{dx}S_p(\Xi)\subseteq D_p(\Xi)$.

With $S_\ell:=S_{p_\ell}(\Xi_\ell)$ and $D_\ell:=D_{p_\ell}(\Xi_\ell)$ for $\ell=1,2,3$, the three-dimensional tensor-product spline de Rham spaces are \cite{buffa2011isogeometric}
\begin{equation}
\label{eq:spline-complex-spaces}
\begin{gathered}
\begin{aligned}
\widehat V_h^0&=S_1\otimes S_2\otimes S_3,\\
\widehat V_h^3&=D_1\otimes D_2\otimes D_3,
\end{aligned}
\quad
\widehat V_h^1=\begin{pmatrix}
D_1\otimes S_2\otimes S_3\\
S_1\otimes D_2\otimes S_3\\
S_1\otimes S_2\otimes D_3
\end{pmatrix},\quad
\widehat V_h^2=\begin{pmatrix}
S_1\otimes D_2\otimes D_3\\
D_1\otimes S_2\otimes D_3\\
D_1\otimes D_2\otimes S_3
\end{pmatrix}.
\end{gathered}
\end{equation}
In Section~\ref{sec:numerics}, all directions use the same degree $p=p_1=p_2=p_3$, the degree of $\widehat V_h^0$. Each component of $\widehat V_h^k$ then has degree $p-1$ in $k$ directions and $p$ in the others.

In two dimensions, the sequence $H^1$--$H(\mathrm{curl})$--$L^2$ \cite{buffa2010isogeometric} used in Section~\ref{sec:numerics} has $\widehat V_h^0=S_1\otimes S_2$, $\widehat V_h^1=(D_1\otimes S_2)\times(S_1\otimes D_2)$ and $\widehat V_h^2=D_1\otimes D_2$, with Piola matrices $P_0=1$, $P_1=A^{-T}$ and $P_2=J^{-1}$. The complementary matrices $\widetilde P_k=J^{-1}P_k^{-T}$ are $\widetilde P_0=J^{-1}$, $\widetilde P_1=J^{-1}A$ and $\widetilde P_2=1$, and for $\Gamma_k=I$ the weights $G_k=J\,P_k^TP_k$ are $G_0=J$, $G_1=JA^{-1}A^{-T}$ and $G_2=J^{-1}$.

The implementation uses scaled B-splines (M-splines) for $D_\ell$ \cite{curry1966polya}, see also \cite[eq.~(23)]{buffa2014isogeometric}.

\section{Proof of the spline superapproximation estimate}
\label{app:spline-multiplier}
We prove Proposition~\ref{prop:spline-multiplier}. As in Section~\ref{sec:general-wam}, all functions are defined on $\widehat\Omega=(0,1)^d$, and we omit the hats. Let $S_h=\bigotimes_{\ell=1}^d S_{p_\ell}(\Xi_\ell)$, with knot vectors $\Xi_\ell=(\xi_{\ell,j})_j$ as in Appendix~\ref{app:mappings}, and let $h=\max_{\ell,j}(\xi_{\ell,j+1}-\xi_{\ell,j})$. Write $\{B_i\}_{i=1}^N$ for the tensor-product B-spline basis of $S_h$, of degree $(p_1,\ldots,p_d)$.

Each $B_i$ is supported on at most $p_\ell+1$ cells in direction $\ell$, so $\operatorname{diam}(\operatorname{supp}B_i)\le C_ph$, and at most $N_p:=\prod_\ell(p_\ell+1)$ basis functions are nonzero at any point. Here $C_p$ depends only on the degree and $d$. Moreover, $L^2$ stability gives
\begin{equation}
\label{eq:coefficient-stability}
    \sum_ic_i^2\|B_i\|^2\le C_{\mathrm{st}}^2\Bigl\|\sum_ic_iB_i\Bigr\|^2
    \qquad\text{for all coefficients }c_i,
\end{equation}
where $C_{\mathrm{st}}$ depends only on the degree and the quasi-uniformity of the mesh. This follows from the local bounds on tensor-product dual coefficient functionals in Schumaker \citep[Theorem~12.5]{Sch2007}, using $0\le B_i\le1$ and the finite overlap of their supports.

\begin{proof}[Proof of Proposition~\ref{prop:spline-multiplier}]
Let $v_h=\sum_ic_iB_i\in S_h$. Choose the Lipschitz representative of $g$ and a point $y_i$ in the interior of $\operatorname{supp}B_i$ for every $i$, and set $z_h:=\sum_ig(y_i)\,c_iB_i\in S_h$. Since $\operatorname{supp}B_i$ is a box, $|g(x)-g(y_i)|\le\|\nabla g\|_{L^\infty}|x-y_i|\le C_ph\|\nabla g\|_{L^\infty}$ for $x\in\operatorname{supp}B_i$. At every point $x$, at most $N_p$ terms of $(gv_h-z_h)(x)=\sum_i(g(x)-g(y_i))c_iB_i(x)$ are nonzero, so the Cauchy--Schwarz inequality gives
\[
    |gv_h-z_h|^2(x)\le N_p\,C_p^2\|\nabla g\|_{L^\infty}^2h^2\sum_ic_i^2B_i(x)^2.
\]
Integrating and using \eqref{eq:coefficient-stability} yields
\[
    \|g v_h-z_h\|^2\le N_p\,C_p^2\|\nabla g\|_{L^\infty}^2h^2\sum_ic_i^2\|B_i\|^2
    \le N_p\,C_p^2C_{\mathrm{st}}^2\|\nabla g\|_{L^\infty}^2h^2\|v_h\|^2.
\]
Since $z_h\in S_h$, this proves \eqref{eq:spline-multiplier} with $C_g=\sqrt{N_p}\,C_pC_{\mathrm{st}}\|\nabla g\|_{L^\infty}$.
\end{proof}

\section{Discrete Hodge stars and the complementary pairing}
\label{app:hodge}
This work originated as a study of the discrete Hodge star operators of Kapidani and V\'azquez \cite{kapidani2022high,kapidani2023high}. Their construction pairs each $V_h^k$ with $V^\ast_{3-k,h}$ from a second spline de Rham sequence. The second sequence uses component degrees one higher than the first and homogeneous boundary conditions, so each paired space has the same dimension.\footnote{In \cite{kapidani2022high}, the sequence with boundary conditions is called primal.} The dual space $V^\ast_{3-k,h}$ is mapped with the complementary Piola matrix $P_{3-k}=J^{-1}P_k^{-T}$.
Kapidani and V\'azquez \cite{kapidani2022high} deduce the stability of the pairing $\int_\Omega u_h\cdot v^\ast_h\,dx$ from the mortar analysis of \cite{buffa2020mortar}. In the language of differential forms, this is the wedge pairing of a $k$-form with a $(3-k)$-form, which is invariant under pullback. Its matrix $K_k$, defined by $(\mathbf v^{\ast})^T K_k \mathbf u = \int_\Omega u_h\cdot v^\ast_h\,dx$, is therefore independent of the geometry and has Kronecker-product structure in the tensor-product basis.
A discrete Hodge star $\star^k_{h,\Gamma}:V_h^k\to V^\ast_{3-k,h}$ is defined, as in \cite[Section~3.2]{kapidani2023high}, by
\[
    \int_\Omega\Gamma_k u_h\cdot v_h\,dx=\int_\Omega \star^k_{h,\Gamma}u_h \cdot v_h\,dx
    \qquad\forall\,v_h\in V_h^k,
\]
so its matrix is $K_k^{-T}M_{G_k}$.
Analogously, a reciprocal Hodge star $\star^\ast_{h,\Gamma^{-1}}:V^\ast_{3-k,h}\to V_h^k$ is defined with the inverse material tensor $\Gamma_k^{-1}$. Its matrix is $K_k^{-1}M^\ast_{G_k^{-1}}$, where $M^\ast_{G_k^{-1}}$ is the $\Gamma_k^{-1}$-weighted mass matrix of $V^\ast_{3-k,h}$. Its logical weight is $G_k^{-1}$, as in \eqref{eq:intro-reciprocal}.
Their continuous counterparts satisfy $\star_{\Gamma^{-1}}\star_{\Gamma}=\mathrm{id}$. The discrete composition need not equal the identity, yet its matrix,
\begin{equation}
\label{eq:intro-hodge-composition}
    K_k^{-1}M^\ast_{G_k^{-1}}K_k^{-T}\,M_{G_k},
\end{equation}
suggests $K_k^{-1}M^\ast_{G^{-1}_k}K_k^{-T}$ as a preconditioner for $M_{G_k}$ that needs only Kronecker solves and one weighted mass product.
For $k=0$, the logical spaces $\widehat V_h^0$ and $\widehat V^\ast_{3,h}$ coincide, and the resulting preconditioner is the weight-adjusted inverse $B_{G_0}$, after accounting for the choice of bases. For $k>0$, preliminary experiments, which we do not report here, suggest that this dual-sequence preconditioner need not be asymptotically exact.

With the complementary space $\widetilde V_h^k$ of Section~\ref{sec:complementary} in place of $V^\ast_{3-k,h}$, no second sequence is needed, $K_k$ and $M^\ast_{G_k^{-1}}$ become $\widehat M$ and $M_{G_k^{-1}}$ by \eqref{eq:intro-pairing} and \eqref{eq:intro-reciprocal}, and \eqref{eq:intro-hodge-composition} becomes $B_{G_k}M_{G_k}$. The pulled-back discrete Hodge star thus changes from a Petrov--Galerkin projection of $G_k\widehat u_h$, whose $L^2$ stability depends on the inf-sup constant of the pairing, to the $L^2$-orthogonal projection onto $\widehat V_h^k$ of Section~\ref{sec:general-wam}.

\section*{Acknowledgments}
OpenAI's ChatGPT and Anthropic's Claude were used during the preparation of this manuscript, including for exploratory mathematical discussion, coding, and drafting of the exposition. All mathematical claims, proofs, computations, citations, and final wording were reviewed, verified, and edited by the authors, who take full responsibility for the manuscript.

\section*{Code and data availability}
Code, data, and software versions are available at \url{https://github.com/jowezarek/wham}.

\bibliographystyle{siamplain}
\bibliography{references}
\end{document}